\documentclass[11pt,a4paper]{article}

\usepackage[T1]{fontenc}
\usepackage[utf8]{inputenc}
\usepackage{lmodern}
\usepackage[margin=27mm]{geometry}
\usepackage{microtype}

\usepackage{amsmath,amssymb,amsthm,mathtools}
\usepackage{booktabs,tabularx,array}
\usepackage{enumitem}
\usepackage[authoryear,round]{natbib}
\usepackage{tikz}
\usetikzlibrary{arrows.meta,positioning}
\usepackage{pgfplots}
\pgfplotsset{compat=1.18}

\usepackage{xurl}
\usepackage[hidelinks]{hyperref}
\usepackage[nameinlink,noabbrev]{cleveref}

\setlist[enumerate]{itemsep=3pt,topsep=5pt}

\newtheorem{theorem}{Theorem}[section]
\newtheorem{proposition}[theorem]{Proposition}
\newtheorem{corollary}[theorem]{Corollary}
\newtheorem{lemma}[theorem]{Lemma}
\theoremstyle{definition}
\newtheorem{definition}[theorem]{Definition}
\theoremstyle{remark}

\DeclareMathOperator{\Var}{Var}
\DeclareMathOperator{\Cov}{Cov}
\DeclareMathOperator{\Conf}{Conf}
\DeclareMathOperator{\SO}{SO}
\DeclareMathOperator{\Stab}{Stab}

\newcommand{\E}{\mathbb E}
\newcommand{\Prob}{\mathbb P}
\newcommand{\R}{\mathbb R}
\newcommand{\Z}{\mathbb Z}
\newcommand{\Torus}{\mathbb T}
\newcommand{\Sphere}{\mathbb S}
\newcommand{\ind}{\mathbf 1}
\newcommand{\dd}{\mathrm d}
\newcommand{\muN}{\bar\mu}
\newcommand{\HH}{\mathcal H}
\newcommand{\WW}{\mathcal W}
\newcommand{\KK}{\mathcal K}
\newcommand{\bB}{\mathbf B}
\newcommand{\bx}{\mathbf x}
\newcommand{\bu}{\mathbf u}
\newcommand{\bp}{\mathbf p}
\newcommand{\bmSize}{\mathbf m}
\newcommand{\fall}[2]{(#1)_{\underline{#2}}}

\newcommand{\Stirling}[2]{%
	\left\{\begin{matrix}#1\\#2\end{matrix}\right\}}

\newcolumntype{Y}{>{\raggedright\arraybackslash}X}

\numberwithin{equation}{section}

\title{
	\textbf{Multi-Set Allocation Occupancy on Measure Spaces:}\\[2mm]
	\textbf{A Unified Moment Framework for Finite Sampling
		and Geometric Coverage}
}

\author{
	Xing-gang Mao%
	\thanks{
		Department of Neurosurgery, Xijing Hospital,
		the Fourth Military Medical University,
		Xi'an, Shaanxi, China.
		Corresponding author.
		E-mail: \texttt{xgmao@fmmu.edu.cn}.
	}
	\and
	Xiao-yan Xue%
	\thanks{
		Department of Pharmacology, School of Pharmacy,
		the Fourth Military Medical University,
		Xi'an, Shaanxi, China.
	}
}

\date{}

\begin{document}
	
	\maketitle
	
	\begin{abstract}
		
		Multi-set allocation occupancy (MAO) studies the occupancy
		spectrum, the vector of measures at all membership depths
		of independently allocated sets.
		We develop a unified representation of its mixed moments
		at every order on finite measure spaces, allowing exact
		depths, thresholds and overlapping occupancy classes.
		The occupancy classes constrain the columns of a binary
		membership matrix, while the allocation laws determine
		the probabilities of its rows.
		The resulting constrained sum is evaluated by coefficient
		recursion at each test-point configuration.
		
		Coincidence partitions account for repeated points,
		including on spaces with both atoms and an atomless part,
		and configuration orbits reduce the remaining integration.
		For uniform fixed-size subsets, the distinct-label orbit
		and falling-factorial row weights recover finite MAO
		exactly, while coincidence partitions recover ordinary
		moments even above the population size.
		
		An orthogonal covariance decomposition and an exact
		finite variance comparison explain how allocation laws
		with the same expected occupancy spectrum can produce
		different fluctuations.
		
		As a common geometric application, we derive arbitrary-order
		moments of threshold occupancy measures and reduce their
		second moments to one-dimensional integrals for Euclidean
		balls and spherical spaces of dimensions one to three,
		and to a two-dimensional integral for an aligned causal
		diamond in four-dimensional Minkowski spacetime.
		Numerical calculations through fourth order are checked
		against independent deployment simulations.
		Under matched one-point inclusion probabilities, the
		seven models have identical mean threshold measures but
		substantially different variances, with maximum-to-minimum
		ratios of approximately $33.5$ and $44.4$ in the two
		configurations examined.
		
	\end{abstract}
	
	
	\section{Introduction}
	\label{sec:introduction}
	
	Let $A_1,\ldots,A_T$ be independently allocated subsets of a
	population. The depth of a population element is the number of
	these subsets containing it. Multi-set allocation occupancy
	(MAO) studies the entire occupancy spectrum, the vector of
	counts or measures at depths $0,\ldots,T$. The common
	intersection is its terminal component. The union and
	threshold coverages are sums of components, and their
	dependence is described by mixed moments of the spectrum.
	
	For a finite population of size $n$, independent uniform
	subsets of specified sizes lead to exact factorial-moment
	expressions. Our purpose is to identify what these expressions
	retain when the population is replaced by a finite measure
	space. The passage from counting to integration preserves
	the membership constraints, but it does not prescribe the
	allocation law or the distribution of test-point configurations.
	
	The distinction is visible in a two-set example. Two independent
	uniform half-subsets of an even population and two independent
	uniform translates of a consecutive half-block on the same cyclic
	population have the same expected occupancy spectrum. Their
	normalized intersection variances are, respectively,
	\[
	\frac{1}{16(n-1)}
	\qquad\text{and}\qquad
	\frac{1}{48}+\frac{1}{6n^2}.
	\]
	The first tends to zero; the second converges to the variance
	of the intersection length of two random semicircles.
	Thus a common one-point spectrum does not determine
	the fluctuations, even with the same population and set sizes.
	
	The same distinction arises in geometric coverage.
	A randomly rotated spherical cap and a randomly translated
	ball clipped by an observation window can be calibrated
	to have the same one-point inclusion probability.
	Their realized measures, two-point containment probabilities
	and relative-configuration laws can nevertheless differ.
	Consequently, equal mean coverage need not imply equal
	coverage variability.
	
	Threshold occupancy provides a natural setting in which
	to examine this distinction.
	For independent allocations $A_1,\ldots,A_T$, the measure
	covered by at least $t$ allocations is
	\[
	X_{\geq t}
	=
	\muN\left\{
	x:\sum_{r=1}^{T}\ind_{\{x\in A_r\}}\geq t
	\right\}.
	\]
	This statistic includes the union fraction at $t=1$,
	the common-intersection fraction at $t=T$, and intermediate
	levels of multiple coverage.
	
	A central computational question is whether these
	statistics can be evaluated across geometrically different
	allocation mechanisms without developing a separate
	occupancy theory for each model.
	The representation developed below separates the
	combinatorial occupancy constraints from the geometric
	containment probabilities and the distribution of test
	configurations.
	
	\subsection{Finite allocation and geometric coverage}
	
	The finite MAO development began with the generalized
	hypergeometric distribution for common intersections
	\citep{MaoXue2018,MaoXue2022}. The MAO allocation
	function and inequalities organize membership constraints
	\citep{MaoXue2025}, and the finite factorial-moment treatment
	extends the analysis beyond the terminal class
	\citep{MaoXue2026Moments}. Related MAO work addresses normal
	and Poisson approximation and allocation conditioned on
	pairwise intersections \citep{Mao2026Limit,Mao2026Second}.
	The present paper recovers the finite fixed-size calculation
	as a specialization, rather than proposing a replacement for it.
	Random-allocation, urn and group-drawing models provide the
	broader finite context
	\citep{Kolchin1978,Holst1986urn,Mikhailov1980group,
		VatutinMikhailov1982,Stadje1990,Mitwalli2002}.
	
	Robbins' formulas express moments of random-set measures through
	joint inclusion probabilities of test points
	\citep{Robbins1944,Robbins1945}. Applied to random depth sets,
	the same argument gives a mixed-moment integral. The question
	here is how to evaluate its integrand from the laws of the
	individual allocations, for an arbitrary list of occupancy
	classes, including overlapping ones. Random linear sets,
	random-set theory and coverage processes supply the probabilistic
	background \citep{Votaw1946,Matheron1975,Hall1988,Molchanov2005};
	geometric probability and stochastic geometry supply
	configuration and intersection formulas
	\citep{Solomon1978,Santalo1976,SchneiderWeil2008,Chiu2013}.
	
	Random covering of the circle provides several precedents
	for the geometric calculations developed below.
	For arcs of fixed, equal length,
	\citet{Stevens1939} obtained classical results on
	complete coverage and uncovered gaps.
	\citet{SiegelHolst1982} extended these calculations
	to random arc lengths, deriving the probability of
	complete coverage and the distribution of the number
	of uncovered gaps.
	
	A related question concerns the proportion of the
	circle covered, whether or not coverage is complete.
	For equal-length arcs, \citet{Siegel1978} obtained
	moments and a distribution formula for the covered
	proportion.
	More generally, \citet{SiegelSpace} related coverage
	moments to the probability of almost-everywhere
	complete coverage and evaluated examples involving
	random arc lengths.
	
	Multiple coverage and vacancy statistics have also
	received considerable attention.
	\citet{Holst1980multiple} studied multiple covering
	of the circle.
	\citet{Henze1986} derived vacancy moments for
	equal-length arcs, while \citet{YadinZacks1982}
	investigated vacancy moments in a circular shadowing
	model.
	Further distributional and moment calculations for
	random arcs were developed by \citet{Huffer1982}.
	In particular, \citet{Huffer1988} considered joint
	moments of the uncovered length and the number of
	gaps.
	For equal-length arcs in asymptotic regimes,
	\citet{HolstHusler1984} obtained joint limit
	distributions involving the uncovered proportion,
	the number of gaps, and the largest and smallest
	gap lengths.
	
	Related covering problems have been investigated
	for spherical caps and in higher dimensions
	\citep{Gilbert1965,Janson1986}.
	Random coverage models also arise in applications
	such as genomic mapping
	\citep{LanderWaterman1988}.
	
	These results provide established geometric and
	probabilistic ingredients for the calculations below.
	The question addressed here is how model-specific
	containment probabilities enter the same mixed-moment
	calculation as finite MAO, and how differences in
	the allocation mechanism affect occupancy fluctuations
	even when the expected occupancy spectrum is unchanged.
	
	\subsection{The structural question}
	
	At a configuration of test points, assign a row of a binary
	matrix to each allocated set and a column to each test point.
	The column sums specify depths; the probabilities of the rows
	come from the allocation laws. This separation leaves three
	tasks: prescribe the admissible matrices, evaluate their
	allocation weights, and integrate over configurations.
	Coincidence partitions and group actions address the last task
	in different ways: the former specify which coordinates are
	equal, and the latter identify configurations with the same
	weights. Neither changes the membership calculation
	(\cref{fig:framework}).
	
	\subsection{Results and organization}
	
	The framework separates three components of an occupancy
	moment calculation: the membership constraints imposed by
	the occupancy classes, the row probabilities determined by
	the allocation laws, and the probability measure on
	test-point configurations.
	This separation identifies the structure shared by finite
	sampling and geometric coverage.
	
	The main results are as follows.
	
	\begin{enumerate}
		
		\item \textbf{A unified representation of mixed occupancy
			moments.}
		\Cref{sec:representation} makes the integrand in the
		classical test-point identity explicit as a constrained
		sum over binary membership matrices, with two equivalent
		coefficient representations.
		The same calculation handles exact depths, thresholds
		and overlapping occupancy classes at every moment order.
		A coefficient recursion evaluates the constrained sum
		for each test-point configuration.
		
		\item \textbf{Exact recovery of finite MAO.}
		\Cref{sec:symmetry} separates the roles of distinct
		population labels, permutation symmetry and fixed-size
		row probabilities.
		For independent uniform subsets of prescribed sizes,
		their combination recovers the finite MAO
		factorial-moment formula as a single-orbit
		specialization, without a limiting argument.
		Coincidence partitions recover ordinary moments at
		every order, including orders exceeding the
		population size.
		
		\item \textbf{Coincidence partitions and configuration
			orbits.}
		\Cref{sec:symmetry} gives the measure of each
		coincidence layer on a standard Borel space and
		subsequently reduces the distinct-point configurations
		within that layer whenever suitable symmetries are
		available.
		This treats atoms and atomless components in a common
		representation.
		In geometric models, the remaining configuration
		variables typically describe relative positions,
		in contrast to the single distinct-label orbit
		of uniform finite sampling.
		
		\item \textbf{Allocation effects beyond the expected
			spectrum.}
		\Cref{sec:fluctuations} specializes the classical
		orthogonal interaction principle to occupancy measures.
		The resulting covariance representation separates
		occupancy-class coefficients from allocation-dependent
		kernels.
		An exact pair-inclusion variance excess quantifies
		the difference between uniform fixed-size sampling
		and alternative allocation laws under the stated
		balance conditions.
		Uniform subsets and cyclic blocks illustrate how
		identical expected occupancy spectra can coexist
		with substantially different fluctuations.
		
		\item \textbf{Geometric containment kernels and
			threshold occupancy moments.}
		\Cref{sec:geometry} provides multi-point containment
		kernels for several geometric allocation mechanisms.
		\Cref{sec:threshold-spaces} specializes the general
		representation to the fraction covered by at least
		$t$ allocations, allowing heterogeneous as well as
		identical allocation sizes.
		The resulting formulas give arbitrary-order threshold
		moments and a truncated depth recursion.
		For Euclidean balls and spherical spaces of dimensions
		one to three, the second moment reduces to a
		one-dimensional integral.
		For aligned causal diamonds in four-dimensional
		Minkowski spacetime, it reduces to a two-dimensional
		integral.
		
		\item \textbf{Geometric comparisons under matched
			inclusion probabilities.}
		\Cref{sec:threshold-spaces} compares threshold
		occupancy moments through fourth order across seven
		geometric models.
		Matching the individual one-point inclusion
		probabilities fixes the entire expected occupancy
		spectrum within each parameter configuration.
		Nevertheless, for three allocations and double
		coverage, the largest and smallest variances differ
		by factors of approximately $33.5$ and $44.4$
		in the heterogeneous and identical-size configurations,
		respectively.
		Deterministic integration, randomized membership
		calculations and direct deployment simulations
		provide complementary numerical checks.
		
	\end{enumerate}
	
	\Cref{sec:calculations} complements these results with
	finite distribution recovery, exact geometric moments,
	finite threshold benchmarks and mixed occupancy
	covariances involving different depth classes.
	
	The appendices provide all-order circular vacancy and
	overlap calculations, coefficient recursions and the
	intersection volume of aligned causal diamonds.
	
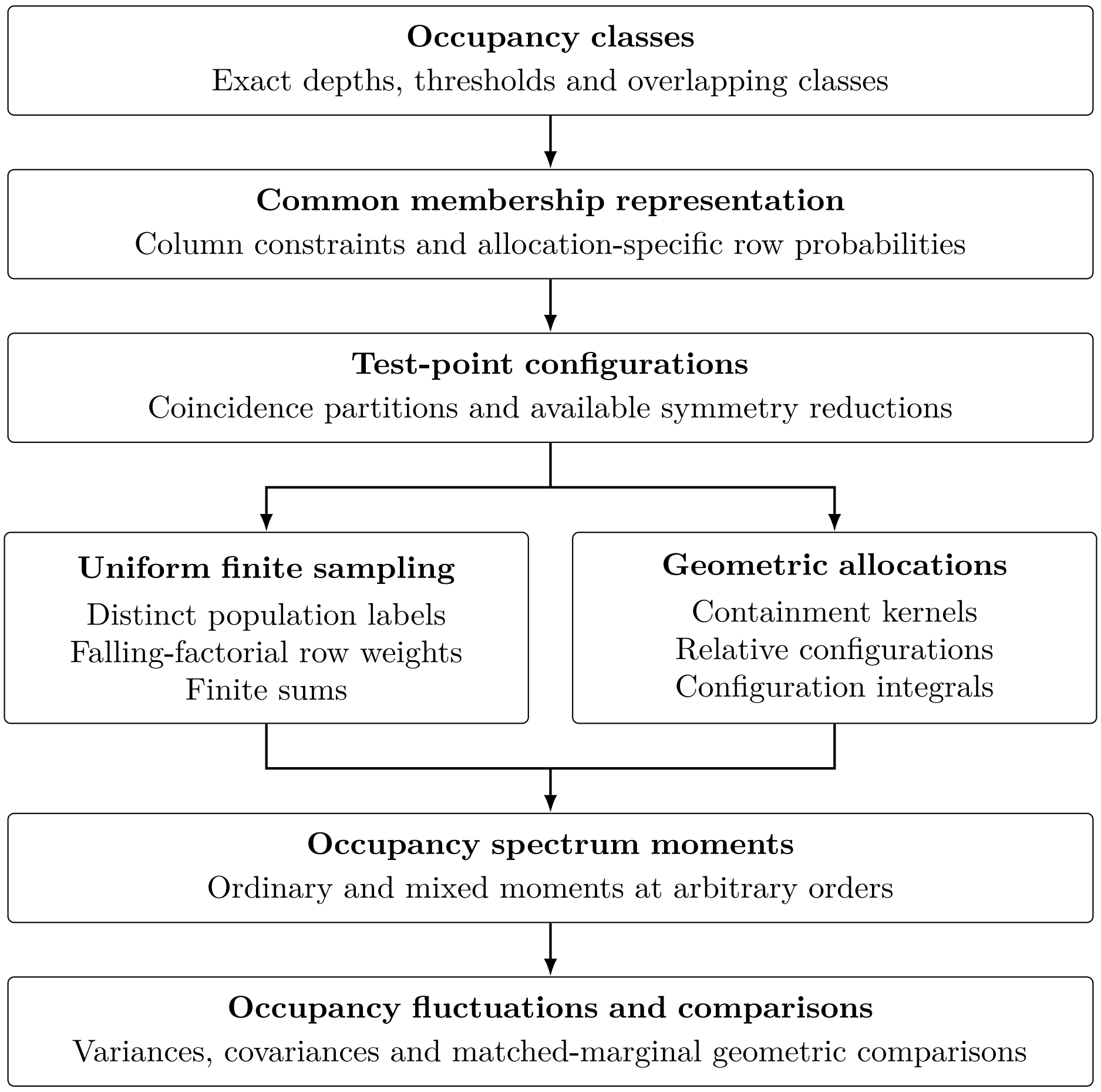
\begin{figure}[htbp]
		\centering
		
		\begin{tikzpicture}[
			node distance=6mm,
			box/.style={
				draw,
				rounded corners=2pt,
				align=center,
				text width=11.8cm,
				inner sep=6pt,
				font=\small
			},
			branch/.style={
				draw,
				rounded corners=2pt,
				align=center,
				text width=5.55cm,
				minimum height=2.15cm,
				inner sep=5pt,
				font=\small
			},
			arr/.style={
				-{Latex[length=2mm]},
				thick
			},
			line/.style={
				thick
			}
			]
			
			
			\node[box] (classes)
			{
				\textbf{Occupancy classes}\\[2pt]
				Exact depths, thresholds and overlapping classes
			};
			
			\node[box,below=of classes] (membership)
			{
				\textbf{Common membership representation}\\[2pt]
				Column constraints and allocation-specific
				row probabilities
			};
			
			\node[box,below=of membership] (config)
			{
				\textbf{Test-point configurations}\\[2pt]
				Coincidence partitions and available
				symmetry reductions
			};
			
			
			\node[
			branch,
			below=10mm of config,
			xshift=-3.20cm
			] (finite)
			{
				\textbf{Uniform finite sampling}\\[3pt]
				Distinct population labels\\
				Falling-factorial row weights\\
				Finite sums
			};
			
			\node[
			branch,
			below=10mm of config,
			xshift=3.20cm
			] (geometric)
			{
				\textbf{Geometric allocations}\\[3pt]
				Containment kernels\\
				Relative configurations\\
				Configuration integrals
			};
			
			
			\node[
			box,
			below=10mm of finite,
			xshift=3.20cm
			] (moments)
			{
				\textbf{Occupancy spectrum moments}\\[2pt]
				Ordinary and mixed moments at arbitrary orders
			};
			
			\node[box,below=of moments] (fluctuations)
			{
				\textbf{Occupancy fluctuations and comparisons}\\[2pt]
				Variances, covariances and
				matched-marginal geometric comparisons
			};
			
			
			\draw[arr] (classes)--(membership);
			
			\draw[arr] (membership)--(config);
			
			\coordinate (split)
			at ([yshift=-5mm]config.south);
			
			\draw[line] (config.south)--(split);
			
			\draw[arr] (split)-|(finite.north);
			
			\draw[arr] (split)-|(geometric.north);
			
			\coordinate (merge)
			at ([yshift=5mm]moments.north);
			
			\draw[line] (finite.south)|-(merge);
			
			\draw[line] (geometric.south)|-(merge);
			
			\draw[arr] (merge)--(moments.north);
			
			\draw[arr] (moments)--(fluctuations);
			
		\end{tikzpicture}
		
		\caption{
			The common MAO moment framework.
			Occupancy classes determine the admissible
			membership matrices, while allocation laws
			determine the row probabilities.
			Uniform finite sampling and geometric allocation
			use different configuration measures and
			evaluation procedures but share the same
			membership constraints.
			The resulting moments permit comparisons of
			occupancy fluctuations even when the expected
			spectra coincide.
		}
		\label{fig:framework}
		
	\end{figure}

	The classical test-point identity, generating functions
	and symmetry reductions provide the underlying tools.
	The contribution of the present framework is to identify
	the common membership structure connecting finite
	factorial moments, general measure-space occupancy
	moments and geometric coverage fluctuations.
	The occupancy constraints remain unchanged when the
	underlying space or allocation mechanism changes;
	the row probabilities and configuration measures
	determine how these constraints are evaluated
	(\cref{fig:framework}).
	
	\section{A common MAO representation on measure spaces}
	\label{sec:representation}
	
	\subsection{Occupancy classes and basic assumptions}
	
	Let $(M,\mathcal A,\mu)$ be a finite measure space with
	$0<\mu(M)<\infty$, and let $\muN=\mu/\mu(M)$.
	On a probability space $(\Omega,\mathcal F,\Prob)$,
	let $A_1,\ldots,A_T$ be independently allocated measurable
	sets. More precisely, take independent sub-$\sigma$-fields
	$\mathcal F_r$ of $\mathcal F$ and assume that
	$$
	(\omega,x)\longmapsto
	I_r(\omega,x)=\ind_{\{x\in A_r(\omega)\}}
	$$
	is $\mathcal F_r\otimes\mathcal A$-measurable. This holds, for
	example, when each set is determined by its own independent
	placement variable through a jointly measurable membership map.
	The main moment formula does not require the diagonal of
	$M^2$ to be measurable; the stronger assumption for the
	coincidence decomposition is stated separately.
	
	Define the depth $D(x)=\sum_{r=1}^{T}I_r(x)$. For
	$B\subseteq\{0,\ldots,T\}$, put
	\begin{equation}
		X_B=\int_M\ind_{\{D(x)\in B\}}\,\muN(\dd x).
		\label{eq:occupancy}
	\end{equation}
	Write $X_t=X_{\{t\}}$, $X_{\ge t}=X_{\{t,\ldots,T\}}$
	and $\mathbf X=(X_0,\ldots,X_T)$. In particular
	$X_B=\sum_{t\in B}X_t$. On $M=[n]$ with normalized
	counting measure, write $K_B=nX_B$.
	
	The spectrum satisfies, for every realization,
	\begin{align}
		\sum_{t=0}^{T}X_t&=1,
		\label{eq:mass}\\
		\sum_{t=0}^{T}tX_t&=\sum_{r=1}^{T}\muN(A_r),
		\label{eq:weightedmass}\\
		\sum_{t=k}^{T}\binom tk X_t
		&=
		\sum_{\substack{S\subseteq[T]\\|S|=k}}
		\muN\left(\bigcap_{r\in S}A_r\right),
		\qquad 1\le k\le T .
		\label{eq:intersectionidentity}
	\end{align}
	These identities count memberships and $k$-subsets of
	memberships at each point. In particular, clipping does
	not invalidate \eqref{eq:weightedmass}; it can make its
	right-hand side random.
	
	\subsection{Single-set membership probabilities}
	
	Fix $\ell\ge1$ and test points
	$\bx=(x_1,\ldots,x_\ell)\in M^\ell$. For
	$S,J\subseteq[\ell]$, define the row probabilities by
	\begin{align}
		h_r(S;\bx)
		&=
		\Prob\bigl(I_r(x_j)=\ind_{\{j\in S\}},\ j\in[\ell]\bigr),
		\label{eq:hit}\\
		\tau_r(J;\bx)
		&=\Prob(x_j\in A_r,\ j\in J),\qquad
		\tau_r(\varnothing;\bx)=1.
		\label{eq:containment}
	\end{align}
	The exact pattern and containment probabilities satisfy
	\begin{align}
		\tau_r(J;\bx)&=\sum_{S\supseteq J}h_r(S;\bx),
		\label{eq:zeta}\\
		h_r(S;\bx)&=
		\sum_{J\supseteq S}(-1)^{|J|-|S|}\tau_r(J;\bx).
		\label{eq:mobius}
	\end{align}
	These Boolean inversion formulas also hold at coincident
	points. Any pattern inconsistent with a coincidence has
	probability zero. Independence is between allocation rows,
	not between the memberships of different points within a row.
	
	\begin{definition}
		For $\bB=(B_1,\ldots,B_\ell)$, define the admissible
		membership matrices
		$$
		\HH_{\bB}
		=
		\left\{H\in\{0,1\}^{T\times\ell}:
		\sum_{r=1}^{T}H_{rj}\in B_j,\ j\in[\ell]\right\}.
		$$
		For row $r$, put $R_r(H)=\{j:H_{rj}=1\}$ and
		$k_r(H)=|R_r(H)|$.
	\end{definition}
	
	\subsection{The mixed-moment representation}
	
	\begin{lemma}[Test-point identity]
		\label{lem:testpoints}
		For arbitrary classes $B_1,\ldots,B_\ell$,
		\begin{equation}
			\E\prod_{j=1}^{\ell}X_{B_j}
			=
			\int_{M^\ell}
			\Prob(D(x_j)\in B_j,\ j\in[\ell])
			\,\muN^{\otimes\ell}(\dd\bx).
			\label{eq:testpoints}
		\end{equation}
	\end{lemma}
	
	\begin{proof}
		Expand the product of integrals in \eqref{eq:occupancy}
		and apply Tonelli's theorem. This is the random-set moment
		argument of \citet{Robbins1944,Robbins1945}, with a
		possibly different depth set for each coordinate.
	\end{proof}
	
	\begin{theorem}[MAO row--column representation]
		\label{thm:representation}
		For every $\ell\ge1$ and any list of classes $\bB$,
		\begin{equation}
			\boxed{
				\E\prod_{j=1}^{\ell}X_{B_j}
				=
				\sum_{H\in\HH_{\bB}}\int_{M^\ell}
				\prod_{r=1}^{T}h_r(R_r(H);\bx)
				\,\muN^{\otimes\ell}(\dd\bx).
			}
			\label{eq:mainrepresentation}
		\end{equation}
		Denote the pointwise sum by
		$$
		\WW_{\bB}(\bx)=
		\sum_{H\in\HH_{\bB}}\prod_{r=1}^{T}h_r(R_r(H);\bx).
		$$
	\end{theorem}
	
	\begin{proof}
		At fixed test points, the independent allocations give
		independent row patterns. The probability of $H$ is the
		product of its row probabilities. The event in
		\eqref{eq:testpoints} is the disjoint union over
		$H\in\HH_{\bB}$. Sum over this finite family and integrate.
	\end{proof}
	
	The admissible family depends only on $T$ and the column
	classes, not on the space or placement law. For instance,
	$\E[X_1X_{\ge1}^2]$ uses one column of depth $1$ and two
	columns of depth at least $1$. No disjointness assumption
	is imposed on these classes. Taking $a_t$ columns of depth
	$t$ gives $\E\prod_{t=0}^{T}X_t^{a_t}$. These monomial
	moments determine the law of $\mathbf X$: it is supported
	on the compact probability simplex, where polynomials are
	dense in the continuous functions. Intersection and vacancy
	moments are therefore special cases of a joint-spectrum
	calculation.
	
	\subsection{Generating functions}
	
	For fixed $\bx$, define the row probability generating
	function
	\begin{equation}
		g_{r,\bx}(\bu)
		=
		\sum_{S\subseteq[\ell]}h_r(S;\bx)\prod_{j\in S}u_j.
		\label{eq:rowpgf}
	\end{equation}
	Expanding $\E\prod_{j=1}^{\ell}\{1+(u_j-1)I_r(x_j)\}$
	gives the equivalent containment form
	\begin{equation}
		g_{r,\bx}(\bu)
		=
		\sum_{J\subseteq[\ell]}\tau_r(J;\bx)
		\prod_{j\in J}(u_j-1).
		\label{eq:containmentpgf}
	\end{equation}
	For a polynomial $P$, put
	$$
	\mathcal C_{\bB}P
	=
	\sum_{\substack{t_j\in B_j\\j\in[\ell]}}
	[u_1^{t_1}\cdots u_\ell^{t_\ell}]P.
	$$
	Then
	\begin{equation}
		\boxed{
			\E\prod_{j=1}^{\ell}X_{B_j}
			=
			\int_{M^\ell}
			\mathcal C_{\bB}\prod_{r=1}^{T}g_{r,\bx}(\bu)
			\,\muN^{\otimes\ell}(\dd\bx).
		}
		\label{eq:pgfmoment}
	\end{equation}
	
	The hit-pattern form gives convolution by nonnegative
	weights. The containment form uses the quantities typically
	supplied by geometry: measures of intersections of placement
	regions. The coefficient array can be computed once per
	configuration and used for all lists of classes of that order.
	The recursion and its cost are given in \cref{app:recursion}.
	Thus arbitrary order refers to a common evaluation rule,
	not to an assumption that higher-point kernels are available
	at the cost of two-point kernels.
	
	\subsection{First and second moments}
	
	Write
	$$
	p_r(x)=\Prob(x\in A_r),
	\qquad q_r(x,y)=\Prob(x,y\in A_r).
	$$
	The expected spectrum is
	\begin{equation}
		\E X_t
		=
		\int_M[z^t]\prod_{r=1}^{T}\{1-p_r(x)+p_r(x)z\}
		\,\muN(\dd x).
		\label{eq:firstmoment}
	\end{equation}
	Call row $r$ balanced if $p_r(x)=p_r$ for
	$\muN$-almost every $x$. If all rows are balanced, set
	$$
	F_B(\bp)
	=
	\Prob\left(\sum_{r=1}^{T}\xi_r\in B\right),
	$$
	where the $\xi_r$ are independent Bernoulli variables
	with parameters $p_r$. Then $\E X_B=F_B(\bp)$.
	Without balance, the spatial averaging in
	\eqref{eq:firstmoment} is performed after forming the
	pointwise depth law.
	
	For two points the general row generating function is
	\begin{align}
		P_r(u,v;x,y)
		={}&1-p_r(x)-p_r(y)+q_r(x,y)\notag\\
		&+\{p_r(x)-q_r(x,y)\}u
		+\{p_r(y)-q_r(x,y)\}v\notag\\
		&+q_r(x,y)uv.
		\label{eq:twopgf}
	\end{align}
	Consequently,
	\begin{equation}
		\E[X_BX_C]
		=
		\int_{M^2}\mathcal C_{B,C}\prod_{r=1}^{T}P_r(u,v;x,y)
		\,\muN(\dd x)\muN(\dd y).
		\label{eq:secondmoment}
	\end{equation}
	In particular, under balance,
	\begin{equation}
		\E X_T=\prod_{r=1}^{T}p_r,\qquad
		\E X_T^2=
		\int_{M^2}\prod_{r=1}^{T}q_r(x,y)\,
		\muN(\dd x)\muN(\dd y).
		\label{eq:terminal}
	\end{equation}
	
	\section{Coincidences, configuration orbits and finite MAO}
	\label{sec:symmetry}
	
	\subsection{Coincidence partitions}
	
	For the coincidence decomposition, assume that $M$
	is standard Borel and $\muN$ is a probability measure.
	The equality strata are then measurable. Write
	$$
	\muN=\mu_{\mathrm c}+\sum_i w_i\delta_{z_i},
	$$
	where $\mu_{\mathrm c}$ is atomless and $z_i$ are the
	distinct point atoms. Define
	$$
	\eta_1=\muN,\qquad
	\eta_k=\sum_i w_i^k\delta_{z_i},\quad k\ge2.
	$$
	Let $\Pi_\ell$ be the set of partitions of $[\ell]$.
	For $\pi=\{C_1,\ldots,C_b\}$ order the blocks by their
	least elements and set $B_{C_h}=\bigcap_{j\in C_h}B_j$.
	Write
	$$
	\Conf_b(M)=
	\{(y_1,\ldots,y_b)\in M^b:y_i\ne y_j\text{ for }i\ne j\}.
	$$
	For this partition, put
	$\bB_\pi=(B_{C_1},\ldots,B_{C_b})$ and
	$$
	m_\pi=\left.
	\bigotimes_{h=1}^{b}\eta_{|C_h|}
	\right|_{\Conf_b(M)}.
	$$
	
	\begin{theorem}[Coincidence decomposition]
		\label{thm:coincidence}
		For arbitrary occupancy classes,
		\begin{equation}
			\E\prod_{j=1}^{\ell}X_{B_j}
			=
			\sum_{\pi\in\Pi_\ell}
			\int_{\Conf_{|\pi|}(M)}
			\WW_{\bB_\pi}(\mathbf y)\,m_\pi(\dd\mathbf y).
			\label{eq:coincidence}
		\end{equation}
	\end{theorem}
	
	\begin{proof}
		Partition $M^\ell$ by the equality relation among its
		coordinates. Within a block of size $k\ge2$, the diagonal
		measure, expressed in the common coordinate, is
		$\muN(\{y\})^{k-1}\muN(\dd y)=\eta_k(\dd y)$ by Tonelli.
		A singleton contributes $\muN$. The product of these
		block measures is restricted to distinct block coordinates
		to obtain the exact equality stratum. All conditions at a
		common coordinate combine by intersection; the resulting
		test-point probability is $\WW_{\bB_\pi}$.
	\end{proof}
	
	A partition with any empty $B_{C_h}$ contributes zero.
	For an atomless measure only the all-singleton partition
	survives. For nonuniform atoms the factors $w_i^{|C_h|}$
	show why both block multiplicities and atom weights matter.
	The change in coincidence mass does not account for all
	differences between spaces: the row probabilities on
	distinct configurations may change as well.
	
	\subsection{Distinct labels and factorial moments}
	
	For $M=[n]$, define
	\begin{equation}
		L(B_1,\ldots,B_\ell)
		=
		\sum_{\bx\in\Conf_\ell([n])}
		\prod_{j=1}^{\ell}\ind_{\{D(x_j)\in B_j\}}.
		\label{eq:L}
	\end{equation}
	For a common class, $L(B,\ldots,B)=\fall{K_B}{\ell}$.
	For pairwise disjoint classes $B^{(1)},\ldots,B^{(s)}$
	repeated $\ell_1,\ldots,\ell_s$ times, respectively,
	$$
	L(\underbrace{B^{(1)},\ldots,B^{(1)}}_{\ell_1},
	\ldots,\underbrace{B^{(s)},\ldots,B^{(s)}}_{\ell_s})
	=
	\prod_{i=1}^{s}\fall{K_{B^{(i)}}}{\ell_i}.
	$$
	A falling factorial enforces distinct labels within its own
	factor. For overlapping classes it need not enforce
	distinctness across factors. For example,
	$$
	K_BK_C=L(B,C)+K_{B\cap C}.
	$$
	More generally, the product of factorials for possibly
	overlapping classes is obtained by summing
	$L(B_{C_1},\ldots,B_{C_b})$ over just those coincidence
	partitions whose blocks contain at most one column from
	each factorial factor. This follows by expanding the
	product over ordered selections and grouping by equal
	labels.
	
	The finite form of \eqref{eq:coincidence} is
	\begin{equation}
		\boxed{
			\E\prod_{j=1}^{\ell}X_{B_j}
			=
			\frac{1}{n^\ell}
			\sum_{\substack{\pi\in\Pi_\ell\\|\pi|\le n}}
			\E L(B_{C_1},\ldots,B_{C_{|\pi|}}).
		}
		\label{eq:finitepartition}
	\end{equation}
	Indeed, on the partition layer each distinct block
	configuration has mass $n^{-\ell}$. In particular,
	\begin{equation}
		\E K_B^\ell
		=
		\sum_{b=1}^{\min(n,\ell)}
		\Stirling{\ell}{b}\,\E\fall{K_B}{b}.
		\label{eq:stirling}
	\end{equation}
	
	\subsection{Invariant allocations and configuration orbits}
	
	Let a finite or compact metrizable group $G$ act
	continuously on a compact metric space $M$.
	Suppose $\muN$ is invariant and the law of each allocation
	is invariant under the action. Here allocation invariance
	means that $gA_r$ and $A_r$ have the same finite-dimensional
	membership probabilities. This implies
	$h_r(S;g\bx)=h_r(S;\bx)$, so $\WW_{\bB}$ is constant
	on each orbit of the diagonal action.
	
	Let $Q_\ell=M^\ell/G$, let $\pi_G$ denote the quotient
	map on the configuration space being used, and equip
	each quotient with the quotient $\sigma$-field: a set
	is measurable if its inverse image is measurable.
	Write $\nu_\ell=(\pi_G)_*\muN^{\otimes\ell}$.
	
	\begin{proposition}[Orbit reduction]
		\label{prop:orbit}
		Under these assumptions,
		\begin{equation}
			\boxed{
				\E\prod_{j=1}^{\ell}X_{B_j}
				=
				\int_{Q_\ell}\overline{\WW}_{\bB}(\omega)\,
				\nu_\ell(\dd\omega).
			}
			\label{eq:orbit}
		\end{equation}
		With the strata of \cref{thm:coincidence}, the two
		reductions can be combined:
		\begin{equation}
			\E\prod_{j=1}^{\ell}X_{B_j}
			=
			\sum_{\pi\in\Pi_\ell}
			\int_{\Conf_{|\pi|}(M)/G}
			\overline{\WW}_{\bB_\pi}(\omega)\,
			(\pi_G)_*m_\pi(\dd\omega).
			\label{eq:stratumorbit}
		\end{equation}
		For a finite population and a permutation group $G$,
		\begin{equation}
			\E L(\bB)
			=
			\sum_{\mathcal O\in\Conf_\ell([n])/G}
			|\mathcal O|\,\WW_{\bB}(\bx_{\mathcal O}),
			\label{eq:finiteorbit}
		\end{equation}
		where $\bx_{\mathcal O}$ is an orbit representative.
	\end{proposition}
	
	\begin{proof}
		The diagonal action preserves equality patterns and the
		row probabilities. On each space the integrand descends
		to a measurable function on the quotient by the definition
		of its $\sigma$-field. Push forward the measure in
		\eqref{eq:mainrepresentation} or \eqref{eq:coincidence}.
		In the finite case, partition the distinct-point sum
		into orbits.
	\end{proof}
	
	The measure of a coincidence layer and the allocation
	weight on an orbit are separate inputs. A quotient need
	not have a uniform configuration law. More generally, if
	the integrand factors measurably through a configuration
	statistic, one can push the target measure forward by that
	statistic without an action preserving the target window.
	This distinction is used for ambient translations below:
	kernel invariance does not imply invariance of the
	observation window under ambient motions.
	
	\begin{table}[htbp]
		\centering
		\small
		\renewcommand{\arraystretch}{1.2}
		\begin{tabularx}{\textwidth}{@{}llYl@{}}
			\toprule
			Space & Group & Remaining configuration & Dimension\\
			\midrule
			$[n]$ & $S_n$ &
			One ordered distinct-point orbit & $0$\\
			$\Z_n^d$ & Translations &
			Relative displacement vectors & Finite\\
			$\Sphere^1$ & $\SO(2)$ &
			Relative angles & $\ell-1$\\
			$\Torus^d$ & Translations &
			Relative displacement vectors & $d(\ell-1)$\\
			$\Sphere^2$ & $\SO(3)$ &
			Relative spherical configurations & $2\ell-3$\\
			$\R^d$ & Euclidean motions &
			Generic full-dimensional configurations &
			$d\ell-d(d+1)/2$\\
			\bottomrule
		\end{tabularx}
		\caption{
			Configuration parameters on generic strata.
			The finite row assumes $\ell\le n$, the sphere row
			$\ell\ge2$, and the Euclidean row $\ell\ge d+1$.
			The last row describes ambient invariants; a bounded
			window induces its own distribution of these variables.
		}
		\label{tab:orbits}
	\end{table}
	
	\subsection{Placement spaces and stabilizers}
	
	A related group action describes the random sets
	themselves. Let $C_r\subseteq M$ be a measurable
	template and $A_r=g_rC_r$ for independent Haar-uniform
	$g_r\in G$. Its placement orbit is identified as a set
	with $G/H_r$, where $H_r=\Stab(C_r)$. The containment
	probability is
	\begin{equation}
		\tau_r(J;\bx)
		=
		\int_G\prod_{j\in J}\ind_{C_r}(g^{-1}x_j)
		\,\lambda_G(\dd g).
		\label{eq:groupcontainment}
	\end{equation}
	For an $m_r$-element template in $[n]$,
	$$
	G=S_n,\qquad H_r\cong S_{m_r}\times S_{n-m_r},
	\qquad
	G/H_r\cong\{A\subseteq[n]:|A|=m_r\}.
	$$
	For a nondegenerate spherical cap,
	$G/H_r=\SO(3)/\SO(2)\cong\Sphere^2$.
	The template orbit specifies the possible allocations.
	The diagonal orbit of an ordered test-point configuration
	specifies which configurations share row probabilities.
	These are different actions for different parts of the
	calculation: the first constructs an allocation law, and
	the second reduces the configurations at which it is evaluated.
	
	\subsection{Single-orbit recovery of finite MAO}
	
	Let $A_r$ be independent uniform subsets of $[n]$ with
	deterministic sizes $m_r$. For $\ell\le n$ distinct
	test labels and $S\subseteq[\ell]$, with $k=|S|$,
	\begin{equation}
		\begin{aligned}
			h_r(S)
			&=\frac{\binom{n-\ell}{m_r-k}}{\binom n{m_r}}\\
			&=\frac{\fall{m_r}{k}\fall{n-m_r}{\ell-k}}{\fall n\ell}.
		\end{aligned}
		\label{eq:finitehit}
	\end{equation}
	The numerator in the first expression counts completions
	after the specified $k$ hits and $\ell-k$ misses.
	Infeasible patterns have probability zero. Define
	\begin{equation}
		\mathcal G_T(\bB;\bmSize,n)
		=
		\sum_{H\in\HH_{\bB}}
		\prod_{r=1}^{T}
		\fall{m_r}{k_r(H)}
		\fall{n-m_r}{\ell-k_r(H)}.
		\label{eq:MAOfunction}
	\end{equation}
	
	\begin{theorem}[Finite MAO from one configuration orbit]
		\label{thm:finite}
		For $1\le\ell\le n$,
		\begin{equation}
			\boxed{
				\E L(\bB)=
				\frac{\mathcal G_T(\bB;\bmSize,n)}{(\fall n\ell)^{T-1}}.
			}
			\label{eq:finiteMAO}
		\end{equation}
		In particular, for a common class $B$,
		\begin{equation}
			\E\fall{K_B}{\ell}
			=
			\frac{\mathcal G_T(B,\ldots,B;\bmSize,n)}
			{(\fall n\ell)^{T-1}}.
			\label{eq:finitefactorial}
		\end{equation}
	\end{theorem}
	
	\begin{proof}
		The symmetric group acts transitively on ordered distinct
		$\ell$-tuples, with
		$$
		\Conf_\ell([n])\cong S_n/S_{n-\ell},
		\qquad
		|\Conf_\ell([n])|=\fall n\ell.
		$$
		By \eqref{eq:finitehit}, the probability of an admissible
		matrix $H$ at one such configuration is its summand in
		\eqref{eq:MAOfunction} divided by $(\fall n\ell)^T$.
		Equation \eqref{eq:finiteorbit} multiplies the constrained
		sum at that configuration by the orbit size $\fall n\ell$.
		The factorial identity follows from \eqref{eq:L}.
	\end{proof}
	
	This recovers the finite MAO factorial-moment representation
	of \citet{MaoXue2025,MaoXue2026Moments} as an exact
	specialization, not as an approximation or limit. The three
	ingredients have separate roles: factorial sampling selects
	distinct labels, permutation symmetry removes relative
	configuration variables, and uniform fixed-size sampling
	gives the row weights. The exponent $T-1$ records $T$ row
	normalizations and one compensating orbit-size factor.
	
	For the terminal class only the all-one matrix is admissible:
	\begin{equation}
		\boxed{
			\E\fall{K_T}{\ell}=
			\frac{\prod_{r=1}^{T}\fall{m_r}{\ell}}{(\fall n\ell)^{T-1}},
			\qquad 1\le\ell\le n.
		}
		\label{eq:terminalfactorial}
	\end{equation}
	The vacancy formula replaces $m_r$ by $n-m_r$.
	For $\ell>n$ the distinct-label sum and the single-class
	falling factorial both vanish; the displayed ratios are
	used only for $\ell\le n$.
	
	If $e_k$ denotes the elementary symmetric polynomial of
	degree $k$, the finite row generating function is
	\begin{equation}
		g_r^{(\ell)}(\bu)
		=
		\frac{1}{\fall n\ell}
		\sum_{k=0}^{\ell}
		\fall{m_r}{k}\fall{n-m_r}{\ell-k}\,e_k(\bu).
		\label{eq:finitepgf}
	\end{equation}
	Equivalently,
	$$
	\E L(\bB)=
	\fall n\ell\,\mathcal C_{\bB}\prod_{r=1}^{T}g_r^{(\ell)}(\bu).
	$$
	The same coefficient recursion as in the measure-space
	formula now needs to be evaluated only once at each
	feasible number of distinct labels, rather than at each
	ordered configuration. For ordinary moments, the class
	intersections attached to each partition specify which
	coefficients to sum.
	
	\subsection{Ordinary moments and exact laws}
	
	Combining \eqref{eq:finitepartition} with
	\cref{thm:finite} gives ordinary mixed moments of every
	order, including orders larger than $n$. Only partitions
	with at most $n$ blocks contribute. The same calculation
	covers mixed falling factorials of overlapping classes
	by using the restricted partitions described after
	\eqref{eq:L}.
	
	For a single class, factorial moments also recover its law.
	With the convention $\fall{x}{0}=1$,
	\begin{equation}
		\Prob(K_B=k)
		=
		\frac{1}{k!}\sum_{j=k}^{n}
		\frac{(-1)^{j-k}}{(j-k)!}\E\fall{K_B}{j}.
		\label{eq:inversion}
	\end{equation}
	This follows by expanding $\E z^{K_B}$ about $z=1$.
	For the whole finite spectrum $(K_0,\ldots,K_T)$, the
	corresponding multivariate expansion uses the mixed
	falling factorials of the disjoint exact-depth classes
	and terminates at total degree $n$.
	
	\subsection{Finite-order symmetry}
	
	Full permutation invariance gives the fixed-size model
	at all orders. Weaker invariance can suffice at a
	specified order.
	
	\begin{corollary}
		\label{cor:transitive}
		Let $1\le\ell\le n$. Suppose a permutation group $G$
		acts $\ell$-transitively on $[n]$. Let the independent
		random sets $A_r$ have $G$-invariant membership laws
		and deterministic sizes $m_r$. Their mixed occupancy
		moments of total order at most $\ell$ equal those of
		independent uniform subsets of the same sizes.
	\end{corollary}
	
	\begin{proof}
		For $j\le\ell$, transitivity makes the probability of
		including $j$ prescribed distinct labels a constant
		$c_{r,j}$. Summing over ordered tuples gives
		$$
		\fall nj c_{r,j}=\fall{m_r}{j}.
		$$
		Hence containment probabilities agree with uniform
		sampling through order $\ell$. Inversion by
		\eqref{eq:mobius} gives agreement of exact patterns.
		The moment and coincidence representations then give
		the result.
	\end{proof}
	
	Agreement of these inclusion probabilities through the
	required order is itself sufficient. Transitivity is one
	way to establish it; invariance under a group with more
	than one configuration orbit need not give the same
	weight on all those orbits.
	
	\section{Allocation symmetry and occupancy fluctuations}
	\label{sec:fluctuations}
	
	\subsection{A covariance representation}
	
	Assume the allocations are balanced. For $S\subseteq[T]$,
	let $\partial_S=\prod_{r\in S}\partial/\partial p_r$.
	Define
	$$
	\gamma_r(x,y)=q_r(x,y)-p_r^2,\qquad
	\KK_S=
	\int_{M^2}\prod_{r\in S}\gamma_r(x,y)\,
	\muN(\dd x)\muN(\dd y),\quad S\ne\varnothing.
	$$
	
	\begin{theorem}[Occupancy covariance]
		\label{thm:covariance}
		For arbitrary occupancy classes $B,C$,
		\begin{equation}
			\boxed{
				\Cov(X_B,X_C)
				=
				\sum_{\varnothing\ne S\subseteq[T]}
				\partial_SF_B(\bp)\,\partial_SF_C(\bp)\,\KK_S.
			}
			\label{eq:covariance}
		\end{equation}
		Each $\KK_S$ is nonnegative, and
		$\KK_{\{r\}}=\Var(\muN(A_r))$.
	\end{theorem}
	
	\begin{proof}
		The polynomial $F_B$ is multi-affine and agrees with
		the occupancy indicator on $\{0,1\}^T$. Its expansion
		about $\bp$, applied to the membership indicators and
		then integrated, yields
		$$
		X_B=F_B(\bp)+
		\sum_{\varnothing\ne S\subseteq[T]}
		\partial_SF_B(\bp)\,Z_S,\qquad
		Z_S=\int_M\prod_{r\in S}(I_r(x)-p_r)\,\muN(\dd x).
		$$
		Each $Z_S$ is centered. If $S\ne H$, an index in
		their symmetric difference occurs in only one factor
		of the integrand for $\E Z_SZ_H$. Independence and
		balance make that expectation zero. On the diagonal,
		Fubini's theorem and independence give $\E Z_S^2=\KK_S$.
		This proves the formula and nonnegativity. For a singleton,
		$Z_{\{r\}}=\muN(A_r)-p_r$.
	\end{proof}
	
	This specializes the classical orthogonal interaction
	principle for independent inputs \citep{Hoeffding1948}.
	For the spectrum, writing
	$\mathbf a_S=(\partial_S F_{\{t\}}(\bp))_{t=0}^{T}$,
	the covariance matrix is
	$\sum_{S\ne\varnothing}\KK_S\mathbf a_S\mathbf a_S^\top$.
	Thus the same allocation integrals serve all exact-depth
	covariances and their class sums. In particular, the
	terminal-class variance has the orthogonal decomposition
	\begin{equation}
		\Var(X_T)
		=
		\sum_{\varnothing\ne S\subseteq[T]}
		\left(\prod_{r\notin S}p_r^2\right)\KK_S.
		\label{eq:terminalvariance}
	\end{equation}
	Its terms are nonnegative even when the kernels
	$\gamma_r$ have both signs. If $\muN(A_r)=p_r$ almost
	surely for each row, the singleton terms vanish. 
	For $T=2$ with fixed set measures,
	\[
	X_1=p_1+p_2-2X_2,
	\]
	and consequently
	\begin{equation}
		\Cov(X_1,X_2)=-2\Var(X_2).
		\label{eq:fixedcovariance}
	\end{equation}
	
	\subsection{Finite uniform sampling}
	
	For a uniform $m_r$-subset of $[n]$, $n\ge2$, write
	$p_r=m_r/n$ and $v_r=p_r(1-p_r)$. The diagonal and
	off-diagonal kernels are
	$$
	\gamma_r(i,j)=
	\begin{cases}
		v_r,&i=j,\\
		-v_r/(n-1),&i\ne j.
	\end{cases}
	$$
	Summing over these two pair orbits gives
	\begin{equation}
		\KK_S=
		\frac{1}{n}
		\left\{1+\frac{(-1)^{|S|}}{(n-1)^{|S|-1}}\right\}
		\prod_{r\in S}v_r.
		\label{eq:finiteinteraction}
	\end{equation}
	For two independently sampled uniform subsets,
	\begin{equation}
		\Var(X_2)=\frac{p_1(1-p_1)p_2(1-p_2)}{n-1}.
		\label{eq:finitevariance}
	\end{equation}
	
	\subsection{Pairwise balance and an exact variance excess}
	
	Let $A$ be a random $m$-subset of $[n]$ satisfying
	$\Prob(i\in A)=p=m/n$ for all $i$. Its law need not be
	uniform on the $m$-subsets. For independent copies
	$A_1,A_2$, write
	$$
	Y=\frac{|A_1\cap A_2|}{n},\qquad
	q_{ij}=\Prob(i,j\in A),\qquad
	q_*=\frac{m(m-1)}{n(n-1)}.
	$$
	
	\begin{theorem}[Variance excess]
		\label{thm:excess}
		For $n\ge2$,
		\begin{equation}
			\boxed{
				\Var(Y)
				=
				\frac{p^2(1-p)^2}{n-1}
				+\frac{1}{n^2}\sum_{i\ne j}(q_{ij}-q_*)^2.
			}
			\label{eq:excess}
		\end{equation}
		The uniform-sampling variance is attained precisely when
		$q_{ij}=q_*$ for every distinct pair.
	\end{theorem}
	
	\begin{proof}
		Fixed cardinality gives $\sum_{i\ne j}q_{ij}=m(m-1)$.
		Independence yields
		$$
		\E Y=p^2,\qquad
		\E Y^2=\frac{np^2+\sum_{i\ne j}q_{ij}^2}{n^2}.
		$$
		Expand the sum of squares about its mean $q_*$.
		The constant part gives the uniform variance
		\eqref{eq:finitevariance}.
	\end{proof}
	
	For a group-invariant allocation, the excess is
	$n^{-2}\sum_a|\mathcal O_a|(q_a-q_*)^2$, where
	$\mathcal O_a$ are the distinct ordered-pair orbits.
	Several orbits can have the same inclusion weight. It is
	the variation of their weights, not the number of orbits,
	that controls the excess. In this two-set fixed-size model,
	$X_1=2p-2Y$ and $X_0=1-2p+Y$, so the variance
	comparison also determines the change in the entire
	spectrum covariance matrix.
	
	\subsection{Uniform subsets and cyclic blocks}
	
	Let $n$ be even. Compare two independent uniform
	$n/2$-subsets of $\Z_n$ with two independent uniform
	translations of $C_n=\{0,\ldots,n/2-1\}$. Both models
	have $\E(X_0,X_1,X_2)=(1/4,1/2,1/4)$. For blocks,
	points at cyclic separation $0\le k\le n/2$ have
	containment probability $q_n(k)=1/2-k/n$.
	
	\begin{proposition}
		\label{prop:blocks}
		For even $n\ge2$,
		\begin{align}
			\Var(X_2^{\mathrm{unif}})
			&=\frac{1}{16(n-1)},\label{eq:uniformlimit}\\
			\Var(X_2^{\mathrm{block}})
			&=\frac{1}{48}+\frac{1}{6n^2}.
			\label{eq:blocklimit}
		\end{align}
		Moreover,
		$$
		X_2^{\mathrm{unif}}\longrightarrow\frac14
		\quad\text{in }L^2,\qquad
		X_2^{\mathrm{block}}\Longrightarrow
		\operatorname{Unif}[0,1/2].
		$$
	\end{proposition}
	
	\begin{proof}
		The first variance follows from \eqref{eq:finitevariance}.
		For blocks, fix one block and translate the other.
		The intersection fraction takes values $1/2-k/n$ for
		$0\le k\le n/2$, with probability $1/n$ at the endpoints
		and $2/n$ at each interior value. Thus
		$$
		\E[(X_2^{\mathrm{block}})^2]
		=
		\frac{1}{n}\left\{\frac14+
		2\sum_{k=1}^{n/2-1}\left(\frac12-\frac{k}{n}\right)^2\right\}
		=
		\frac1{12}+\frac1{6n^2}.
		$$
		Subtract $1/16$. The discrete block distribution converges
		by Riemann sums to the stated uniform law.
	\end{proof}
	
	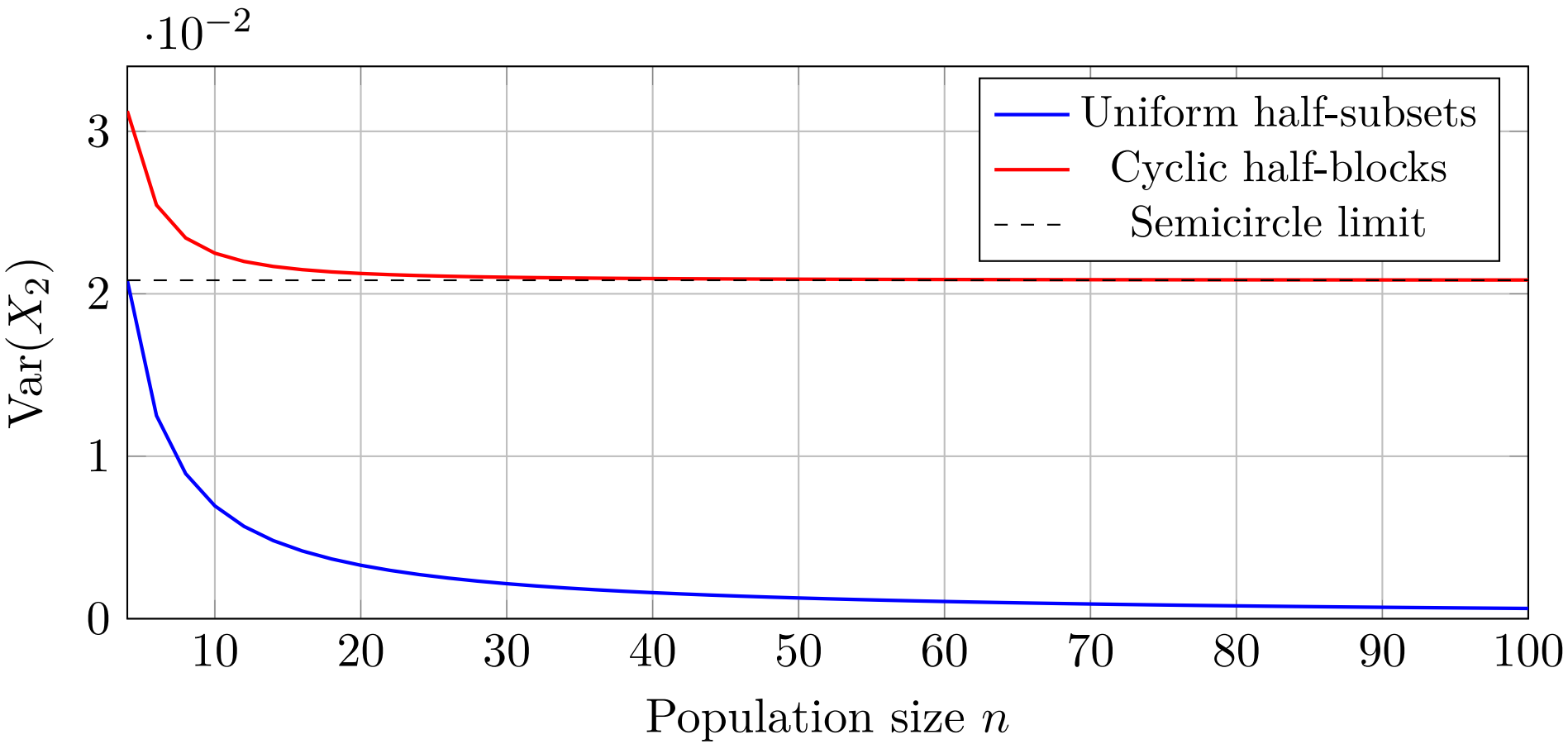
\begin{figure}[htbp]
		\centering
		\begin{tikzpicture}
			\begin{axis}[
				width=0.82\textwidth,
				height=6cm,
				xlabel={Population size $n$},
				ylabel={$\Var(X_2)$},
				xmin=4,xmax=100,
				ymin=0,ymax=0.034,
				grid=major,
				legend style={
					font=\small,
					at={(0.98,0.98)},
					anchor=north east
				}
				]
				\addplot[blue,thick,domain=4:100,samples=49]
				{1/(16*(x-1))};
				\addlegendentry{Uniform half-subsets}
				\addplot[red,thick,domain=4:100,samples=49]
				{1/48+1/(6*x^2)};
				\addlegendentry{Cyclic half-blocks}
				\addplot[black,dashed,domain=4:100,samples=2]
				{1/48};
				\addlegendentry{Semicircle limit}
			\end{axis}
		\end{tikzpicture}
		\caption{
			Exact variances for even population sizes.
			The curves join the even-size values.
			Cyclic blocks retain the relative-position
			dependence that survives in the semicircle model.
		}
		\label{fig:variances}
	\end{figure}
	
	The probability of coincident test labels is $1/n$ in
	both models. The different fluctuation limits are
	therefore not an effect of coincidence mass: the exact
	excess in \eqref{eq:excess} comes from the distinct-pair
	inclusion weights. Since $X_0=X_2$ and $X_1=1-2X_2$
	in both models, the different limits extend to the
	joint spectrum and, by boundedness, to its mixed moments.
	
	\subsection{Geometry-preserving approximation}
	
	Suppose $A_r^{(n)}$ and $A_r$ are coupled random sets on
	the same probability measure space. Outside the union of
	their symmetric differences, all memberships agree, so
	\begin{equation}
		|X_B^{(n)}-X_B|
		\le\sum_{r=1}^{T}\muN(A_r^{(n)}\triangle A_r).
		\label{eq:stability}
	\end{equation}
	For any fixed order $\ell$, telescoping products in
	$[0,1]$ gives
	\begin{equation}
		\left|
		\E\prod_{j=1}^{\ell}X_{B_j}^{(n)}
		-\E\prod_{j=1}^{\ell}X_{B_j}
		\right|
		\le
		\ell\sum_{r=1}^{T}\E\muN(A_r^{(n)}\triangle A_r).
		\label{eq:momentstability}
	\end{equation}
	For even $n$, rounding each uniform semicircle start
	down to the nearest of $n$ equal grid points makes its
	cell union a uniform cyclic half-block, with symmetric
	difference of measure at most $2/n$ on the unit circle.
	Thus the discrete block model approximates the
	semicircle spectrum at every fixed moment order.
	Uniformly selecting half the cells does not preserve
	this allocation law.
	
	\section{Geometric allocations and their containment kernels}
	\label{sec:geometry}
	
	\subsection{A common configuration integral}
	
	The kernels below are inputs to the same row generating
	function \eqref{eq:containmentpgf}. At order $\ell$ one
	uses containment probabilities for the nonempty subsets
	of the $\ell$ test columns; an all-depth calculation
	generally needs more than the two-point kernel.
	Second moments are a useful specialization because many
	geometries admit a scalar configuration variable.
	
	For balanced allocations with
	$q_r(x,y)=q_r(\rho(x,y))$, let $\omega_M$ be the distance
	density of two independent $\muN$-distributed test points,
	when it exists. Put
	$$
	P_r(u,v;\rho)=
	1-2p_r+q_r(\rho)+(p_r-q_r(\rho))(u+v)+q_r(\rho)uv .
	$$
	Equation \eqref{eq:secondmoment} becomes
	\begin{equation}
		\boxed{
			\E[X_BX_C]=
			\int \mathcal C_{B,C}\prod_{r=1}^{T}P_r(u,v;\rho)
			\,\omega_M(\rho)\,\dd\rho .
		}
		\label{eq:radial}
	\end{equation}
	Without a density one integrates against the distance law
	itself. For anisotropic grains one can instead use the
	displacement vector and its distribution. The kernel
	records the allocation mechanism; the configuration law
	records the target. These inputs can differ even when the
	one-point probabilities agree.
	
	\subsection{Circular arcs}
	
	Let $M=\Sphere^1(L)$ be a circle of circumference $L$.
	Place an arc of length $a_r\in[0,L]$ by a uniform rotation.
	Then
	\begin{equation}
		p_r=\frac{a_r}{L},\qquad
		q_r(\rho)=
		\frac{(a_r-\rho)_++(a_r-L+\rho)_+}{L},
		\quad 0\le\rho\le L/2.
		\label{eq:circle}
	\end{equation}
	The distance density is $2/L$ on $(0,L/2)$.
	For a nonempty group of selected points, let
	$g_1,\ldots,g_s$ be the cyclic spacings between their
	distinct locations, with sum $L$. The higher containment
	probability is
	\begin{equation}
		\tau_r(J;\bx)=\frac1L\sum_{i=1}^{s}(g_i-L+a_r)_+.
		\label{eq:circlespacings}
	\end{equation}
	It measures placements of the complementary arc that
	avoid all the selected points.
	
	For two semicircles,
	\begin{equation}
		\E X_2=\frac14,\qquad
		\E[X_2^2]=\frac1{12},\qquad
		\Var(X_2)=\frac1{48}.
		\label{eq:semicircle}
	\end{equation}
	The all-order vacancy formula and the mixed-spectrum
	calculation for two arcs appear in \cref{app:circle}.
	
	\subsection{Clipped intervals}
	
	Let $M=[0,L]$. Place an interval of length $a_r>0$ with
	left endpoint uniform on $[-a_r,L]$, and intersect it
	with $M$. For nonempty $J$,
	\begin{equation}
		\tau_r(J;\bx)=
		\frac{(a_r-\max_{j\in J}x_j+\min_{j\in J}x_j)_+}{L+a_r}.
		\label{eq:intervalmulti}
	\end{equation}
	Thus $p_r=a_r/(L+a_r)$,
	$q_r(\rho)=(a_r-\rho)_+/(L+a_r)$, and the distance
	density is $2(L-\rho)/L^2$ on $(0,L)$. The extended
	placement domain is important: a left endpoint drawn
	only inside $M$ generally gives nonconstant $p_r(x)$.
	
	For $\ell\ge2$, the range of $\ell$ independent uniform
	points has density
	$\ell(\ell-1)s^{\ell-2}(L-s)/L^\ell$ on $(0,L)$.
	For the terminal class the row weights depend only on
	this range, so
	\begin{equation}
		\boxed{
			\E[X_T^\ell]
			=
			\frac{\ell(\ell-1)}{L^\ell}
			\int_0^L s^{\ell-2}(L-s)
			\prod_{r=1}^{T}\frac{(a_r-s)_+}{L+a_r}\,\dd s.
		}
		\label{eq:intervalall}
	\end{equation}
	For other classes, \eqref{eq:intervalmulti} supplies the
	ranges of the separate selected subsets in the row PGF.
	For $L=1$, $T=2$, and $a_1=a_2=1/2$,
	$$
	\E X_2=\frac19,\qquad
	\E[X_2^2]=\frac7{216},\qquad
	\E[X_2^3]=\frac1{90},\qquad
	\Var(X_2)=\frac{13}{648}.
	$$
	
	\subsection{Spherical caps}
	
	Let $M=\Sphere^2(R)$. A cap of angular radius
	$\alpha\in(0,\pi)$ is placed by a uniform rotation.
	Its normalized area is $p_\alpha=(1-\cos\alpha)/2$.
	For $\widehat x_j=x_j/R$,
	\begin{equation}
		\tau_\alpha(J;\bx)=
		\frac1{4\pi}\int_{\Sphere^2(1)}
		\prod_{j\in J}\ind_{\{u\cdot\widehat x_j\ge\cos\alpha\}}
		\,\dd\sigma(u).
		\label{eq:capmulti}
	\end{equation}
	For two points at angular separation $\theta$, the
	one-dimensional expression is
	\begin{equation}
		q_\alpha(\theta)
		=
		\frac1{4\pi}\int_0^\alpha
		L_\alpha(\varphi,\theta)\sin\varphi\,\dd\varphi ,
		\label{eq:capintegral}
	\end{equation}
	where $L_\alpha$ is the length of the set of azimuths
	$\lambda\in[0,2\pi)$ satisfying
	$$
	\cos\varphi\cos\theta+
	\sin\varphi\sin\theta\cos\lambda\ge\cos\alpha.
	$$
	If $\sin\varphi\sin\theta>0$, set
	$$
	c=\frac{\cos\alpha-\cos\varphi\cos\theta}
	{\sin\varphi\sin\theta}.
	$$
	Then $L_\alpha$ is $2\pi$ if $c\le-1$, is $2\arccos c$
	if $-1<c<1$, and is zero if $c\ge1$. Endpoint cases
	follow from the azimuth inequality.
	
	For $0<\alpha\le\pi/2$ and $0<\theta<2\alpha$,
	the lens formula is
	\begin{equation}
		q_\alpha(\theta)=
		\frac{2\pi-2\psi_\alpha(\theta)
			-4\phi_\alpha(\theta)\cos\alpha}{4\pi},
		\label{eq:caplens}
	\end{equation}
	where
	$$
	\phi_\alpha(\theta)=
	\arccos\left(\cot\alpha\tan\frac\theta2\right),\qquad
	\psi_\alpha(\theta)=
	\arccos\left(\frac{\cos\theta-\cos^2\alpha}{\sin^2\alpha}\right).
	$$
	Here $q_\alpha(0)=p_\alpha$ and $q_\alpha(\theta)=0$
	for $\theta\ge2\alpha$. For larger caps, complementation
	gives $q_\alpha(\theta)=2p_\alpha-1+q_{\pi-\alpha}(\theta)$.
	
	The angular distance density is $\sin\theta/2$ on
	$(0,\pi)$. Hence for two caps,
	$$
	\E[X_2^2]=\frac12\int_0^\pi
	q_{\alpha_1}(\theta)q_{\alpha_2}(\theta)\sin\theta\,\dd\theta.
	$$
	For hemispheres, $q_{\pi/2}(\theta)=(\pi-\theta)/(2\pi)$,
	giving
	\begin{equation}
		\E[X_2^2]=\frac18-\frac1{2\pi^2},\qquad
		\Var(X_2)=\frac1{16}-\frac1{2\pi^2}.
		\label{eq:hemisphere}
	\end{equation}
	
	\subsection{Ambient translations and Euclidean balls}
	
	Let $W\subset\R^d$ be a compact window of positive volume,
	and $C_r$ a compact grain of positive volume. Draw the
	translation vector $U_r$ uniformly from $W\oplus(-C_r)$
	and define $A_r=W\cap(U_r+C_r)$. For nonempty $J$,
	\begin{equation}
		\boxed{
			\tau_r(J;\bx)=
			\frac{\left|\bigcap_{j\in J}(x_j-C_r)\right|}
			{|W\oplus(-C_r)|}.
		}
		\label{eq:ambient}
	\end{equation}
	Here $|\cdot|$ denotes Euclidean volume. Every translation
	in the numerator belongs to the placement domain, so the
	allocation is balanced, with
	$p_r=|C_r|/|W\oplus(-C_r)|$. The numerator is unchanged
	by a common translation of the test points in the
	ambient space. This is a reduction of the kernels,
	not a translation action on the bounded window.
	
	For $W=B_d(R)$ and $C_r=B_d(a_r)$, put
	$$
	\kappa_d=\frac{\pi^{d/2}}{\Gamma(d/2+1)},\qquad
	J_d(z)=I_{1-z^2}\left(\frac{d+1}{2},\frac12\right),
	\quad 0\le z\le1,
	$$
	with $J_d(z)=0$ for $z>1$.
	Here $I_x$ is the regularized incomplete beta function.
	The intersection volume of two radius-$a$ balls at
	separation $\rho$, divided by one ball's volume, is
	$J_d(\rho/(2a))$. Hence
	\begin{equation}
		p_r=\left(\frac{a_r}{R+a_r}\right)^d,\qquad
		q_r(\rho)=p_rJ_d\left(\frac{\rho}{2a_r}\right).
		\label{eq:ball}
	\end{equation}
	At higher orders one uses
	$$
	\tau_r(J;\bx)=
	\frac{|\bigcap_{j\in J}B_d(x_j,a_r)|}{\kappa_d(R+a_r)^d},
	\qquad J\ne\varnothing.
	$$
	The target distance density is
	\begin{equation}
		\omega_{B_d(R)}(\rho)=
		\frac{d\rho^{d-1}}{R^d}J_d\left(\frac{\rho}{2R}\right),
		\qquad 0<\rho<2R .
		\label{eq:balldistance}
	\end{equation}
	Indeed, the displacement density is the window
	covariogram divided by $|W|^2$; radial integration
	gives \eqref{eq:balldistance}.
	
	In dimensions one to three, for $0\le z\le1$,
	\begin{align*}
		J_1(z)&=1-z,\\
		J_2(z)&=\frac2\pi\{\arccos z-z\sqrt{1-z^2}\},\\
		J_3(z)&=1-\frac32z+\frac12z^3.
	\end{align*}
	For the terminal class,
	\begin{equation}
		\E[X_T^2]=
		\left(\prod_{r=1}^{T}p_r\right)
		\int_0^{2R}\prod_{r=1}^{T}J_d\left(\frac{\rho}{2a_r}\right)
		\,\omega_{B_d(R)}(\rho)\,\dd\rho.
		\label{eq:ballmoment}
	\end{equation}
	The one-dimensional ball model agrees with the interval
	model with target length $2R$ and grain lengths $2a_r$.
	
	\subsection{Rectangular grains}
	
	Let $W=\prod_{i=1}^{d}[0,L_i]$ and
	$C_r=\prod_{i=1}^{d}[0,a_{r,i}]$, with the lower
	corner uniform on $\prod_i[-a_{r,i},L_i]$. Then
	$p_r=\prod_{i=1}^{d}a_{r,i}/(L_i+a_{r,i})$, and
	for nonempty $J$,
	\begin{equation}
		\tau_r(J;\bx)=
		\prod_{i=1}^{d}
		\frac{(a_{r,i}-\max_{j\in J}x_{j,i}+\min_{j\in J}x_{j,i})_+}
		{L_i+a_{r,i}}.
		\label{eq:boxmulti}
	\end{equation}
	For signed displacement $h=y-x$,
	$$
	q_r(h)=\prod_{i=1}^{d}\frac{(a_{r,i}-|h_i|)_+}{L_i+a_{r,i}},
	\qquad
	f_W(h)=\prod_{i=1}^{d}\frac{(L_i-|h_i|)_+}{L_i^2}.
	$$
	The vector form of \eqref{eq:radial} applies. For the
	terminal class the integral factors:
	\begin{equation}
		\E[X_T^2]
		=
		\prod_{i=1}^{d}\left\{
		\int_0^{L_i}\frac{2(L_i-s)}{L_i^2}
		\prod_{r=1}^{T}\frac{(a_{r,i}-s)_+}{L_i+a_{r,i}}\,\dd s
		\right\}.
		\label{eq:boxmoment}
	\end{equation}
	Higher terminal moments likewise factor into the
	one-dimensional moments in \eqref{eq:intervalall}.
	
	\subsection{Finite and continuous translation tori}
	
	Let $G$ be a finite abelian group or a flat torus, with
	normalized Haar measure $\lambda$. For measurable
	templates $C_r$, take $A_r=U_r+C_r$ with independent
	$U_r\sim\lambda$. Then
	$$
	p_r=\lambda(C_r),\qquad
	\tau_r(J;\bx)=
	\lambda\left(\bigcap_{j\in J}(x_j-C_r)\right),
	\quad J\ne\varnothing .
	$$
	For $h=y-x$, this gives
	\begin{equation}
		q_r(h)=\lambda(C_r\cap(C_r-h)).
		\label{eq:torus}
	\end{equation}
	Conditional on the first test point, its displacements to
	the remaining independent uniform points are independent
	Haar-uniform variables. Consequently, at any order,
	\begin{equation}
		\boxed{
			\E\prod_{j=1}^{\ell}X_{B_j}
			=
			\int_{G^{\ell-1}}
			\WW_{\bB}(0,h_2,\ldots,h_\ell)
			\prod_{j=2}^{\ell}\lambda(\dd h_j).
		}
		\label{eq:torusall}
	\end{equation}
	For finite $G$, this is a normalized finite sum and
	already includes repeated labels. Unlike full permutation
	symmetry, translation symmetry retains the relative
	displacements, on both finite and continuous tori.
	
	On a rectangular torus with periods $L_i$, an axis-aligned
	grain of lengths $a_{r,i}\le L_i$ has
	$$
	q_r(\boldsymbol\rho)=
	\prod_{i=1}^{d}
	\frac{(a_{r,i}-\rho_i)_++(a_{r,i}-L_i+\rho_i)_+}{L_i},
	\qquad \rho_i\in[0,L_i/2].
	$$
	For a disk of radius $a\le\min(L_1,L_2)/2$, define
	$$
	\mathcal L_a(s)=
	\begin{cases}
		2a^2\arccos(s/(2a))
		-\dfrac{s}{2}\sqrt{4a^2-s^2}, & 0\le s<2a,\\
		0, & s\ge2a.
	\end{cases}
	$$
	For the period lattice $\Lambda=L_1\Z\times L_2\Z$,
	\begin{equation}
		q_a(h)=
		\frac1{L_1L_2}\sum_{\lambda\in\Lambda}
		\mathcal L_a(\|h+\lambda\|).
		\label{eq:periodicdisk}
	\end{equation}
	Only finitely many images contribute for a given
	displacement. The sum accounts for overlaps across
	the fundamental-domain boundary.
	
	\subsection{The geometric inputs in one table}
	
	\begin{table}[htbp]
		\centering
		\footnotesize
		\renewcommand{\arraystretch}{1.35}
		\begin{tabularx}{\textwidth}{@{}p{2.3cm}YY@{}}
			\toprule
			Allocation & Two-point containment kernel &
			Configuration measure\\
			\midrule
			Circle, arc of length $a$ &
			$\{(a-\rho)_++(a-L+\rho)_+\}/L$ &
			$2\,\dd\rho/L$ on $(0,L/2)$\\
			
			Segment, clipped interval &
			$(a-\rho)_+/(L+a)$ &
			$2(L-\rho)\,\dd\rho/L^2$ on $(0,L)$\\
			
			Sphere, cap of radius $\alpha$ &
			$q_\alpha(\theta)$ in
			\eqref{eq:capintegral}--\eqref{eq:caplens} &
			$\sin\theta\,\dd\theta/2$ on $(0,\pi)$\\
			
			Euclidean ball, clipped ball &
			$pJ_d(\rho/(2a))$ &
			Equation \eqref{eq:balldistance}\\
			
			Hyperrectangle, clipped box &
			$\prod_i(a_i-|h_i|)_+/(L_i+a_i)$ &
			$\prod_i(L_i-|h_i|)_+\,\dd h_i/L_i^2$\\
			
			Translation torus, template $C$ &
			$\lambda(C\cap(C-h))$ &
			Normalized Haar measure $\lambda(\dd h)$\\
			\bottomrule
		\end{tabularx}
		\caption{
			Inputs to the common second-moment formula.
			The allocation law supplies the containment kernel;
			the target supplies the configuration measure.
			Neither input depends on the requested occupancy
			classes.
		}
		\label{tab:kernels}
	\end{table}
	
	\begin{figure}[htbp]
		\centering
		\begin{tikzpicture}
			\begin{axis}[
				width=0.47\textwidth,height=5.6cm,
				xlabel={Separation $\rho$},ylabel={$q(\rho)$},
				xmin=0,xmax=3.2,ymin=0,ymax=0.55,
				grid=major,
				legend style={font=\scriptsize,
					at={(0.98,0.98)},anchor=north east}
				]
				\addplot[blue,thick,domain=0:0.5,samples=30]
				{0.5-x};
				\addlegendentry{Semicircle}
				\addplot[red,dashed,thick,domain=0:1,samples=30]
				{(1-x)/3};
				\addlegendentry{Clipped interval}
				\addplot[green!50!black,thick,domain=0:pi,samples=60]
				{(pi-x)/(2*pi)};
				\addlegendentry{Hemisphere}
				\addplot[violet,dotted,very thick,domain=0:1,samples=60]
				{(1-1.5*x+0.5*x^3)/27};
				\addlegendentry{Clipped 3-ball}
			\end{axis}
		\end{tikzpicture}
		\hfill
		\begin{tikzpicture}
			\begin{axis}[
				width=0.47\textwidth,height=5.6cm,
				xlabel={Separation $\rho$},ylabel={$\omega_M(\rho)$},
				xmin=0,xmax=3.2,ymin=0,ymax=2.2,
				grid=major
				]
				\addplot[blue,thick,domain=0:0.5,samples=2]{2};
				\addplot[red,dashed,thick,domain=0:2,samples=30]
				{(2-x)/2};
				\addplot[green!50!black,thick,domain=0:pi,samples=80]
				{sin(deg(x))/2};
				\addplot[violet,dotted,very thick,domain=0:2,samples=80]
				{3*x^2*(1-0.75*x+x^3/16)};
			\end{axis}
		\end{tikzpicture}
		\caption{
			Containment kernels and target distance densities.
			The circle has circumference one. The segment has
			length two and the clipped interval has length one.
			The sphere and the three-dimensional ball have
			radius one, and the clipped ball has radius $1/2$.
			On the sphere, $\rho$ denotes angular separation.
			Colors and line styles agree between panels.
		}
		\label{fig:kernels}
	\end{figure}
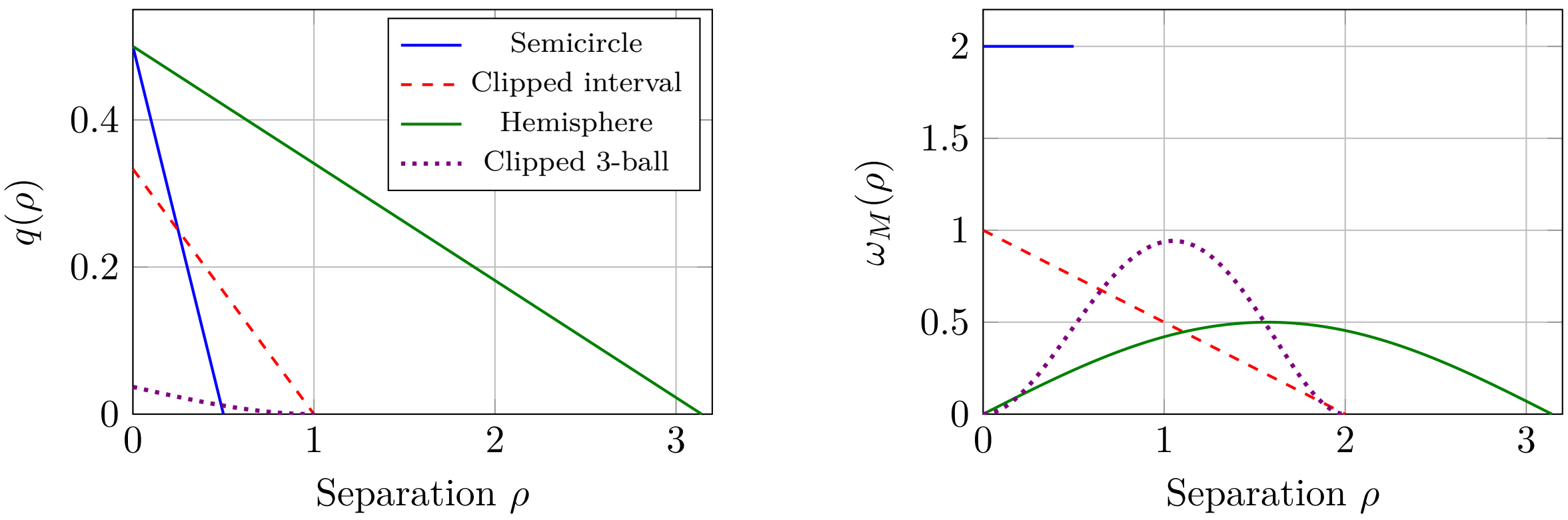
	
	\subsection{Boundary clipping and covariance}
	
	Clipping can make the individual set measures random,
	even when the allocations are balanced. For two
	balanced independent sets, put
	$$
	K_r=\Var(\muN(A_r)),\qquad K_{12}=\KK_{\{1,2\}}.
	$$
	The covariance theorem gives
	\begin{equation}
		\begin{aligned}
			\Cov(X_1,X_2)
			={}&p_2(1-2p_2)K_1\\
			&+p_1(1-2p_1)K_2-2K_{12}.
		\end{aligned}
		\label{eq:clippingcovariance}
	\end{equation}
	The singleton contributions here are absent in the
	fixed-measure case. The following example shows that
	they can change the sign of an off-diagonal entry of
	the spectrum covariance matrix.
	
	\begin{proposition}[Clipped-cube covariance]
		\label{prop:cubes}
		Let $W=[0,1]^d$ and let two copies of $[0,1/2]^d$
		be independently translated with lower corners
		uniform on $[-1/2,1]^d$, then clipped to $W$.
		Their occupancy covariance is
		\begin{equation}
			\Cov(X_1,X_2)
			=
			\frac{2}{648^d}
			\{30^d-21^d-24^d+8^d\}.
			\label{eq:cubes}
		\end{equation}
		It is negative for $d=1,2$ and positive for $d\ge3$.
	\end{proposition}
	
	\begin{proof}
		Write $V_r=|A_r|$ and $Y=|A_1\cap A_2|$.
		The interval integrals and coordinate independence give
		$$
		\E V_r=3^{-d},\qquad
		\E[V_r^2]=(5/36)^d,\qquad
		\E Y=9^{-d},\qquad
		\E[Y^2]=(7/216)^d.
		$$
		Balance and independence yield
		$\E[Y\mid A_r]=3^{-d}V_r$, where conditioning on $A_r$
		can be taken as conditioning on its placement.
		Using $X_1=V_1+V_2-2Y$ gives
		$$
		\Cov(X_1,X_2)
		=
		2\{(5/108)^d-(1/27)^d-(7/216)^d+(1/81)^d\},
		$$
		which equals \eqref{eq:cubes}.
		The integer expression in braces in \eqref{eq:cubes}
		is $-7$ for $d=1$ and $-53$ for $d=2$.
		For $d\ge3$,
		$(21/30)^d+(24/30)^d\le0.7^3+0.8^3<1$,
		so it is positive.
	\end{proof}
	
	
	\section{Threshold occupancy measures:
		moment formulas and numerical comparisons}
	\label{sec:threshold-spaces}
	
	The geometric containment kernels developed in
	\cref{sec:geometry} are not restricted to any particular
	occupancy class. They supply the allocation-dependent
	inputs for arbitrary ordinary and mixed occupancy moments.
	
	We now fix a common occupancy statistic and vary the
	underlying space and allocation mechanism. The statistic
	of interest is the fraction of the observation space
	covered by at least $t$ allocations.
	
	This specialization serves two purposes. First, it gives
	directly computable moment formulas for heterogeneous
	and identical allocation sizes. Second, it permits
	comparisons across geometries under matched one-point
	inclusion probabilities.
	
	We consider seven models: the Euclidean balls
	$B^1$, $B^2$ and $B^3$, the spherical spaces
	$\Sphere^1$, $\Sphere^2$ and $\Sphere^3$, and a finite
	causal diamond in four-dimensional Minkowski spacetime.
	
	\subsection{Threshold classes and arbitrary-order moments}
	\label{subsec:ts-general}
	
	For $1\leq t\leq T$, put
	\[
	\mathcal B_t=\{t,t+1,\ldots,T\}.
	\]
	The threshold occupancy measure is
	\begin{equation}
		\boxed{
			X_{\geq t}
			=
			X_{\mathcal B_t}
			=
			\muN\{x:D(x)\geq t\}
			=
			\sum_{k=t}^{T}X_k.
		}
		\label{eq:ts-measure}
	\end{equation}
	
	The cases $t=1$ and $t=T$ correspond to the union fraction
	and the common-intersection fraction, respectively.
	Intermediate thresholds describe multiple coverage.
	
	If the observation measure is not normalized and
	$V=\mu(M)$, the corresponding threshold-covered volume
	is $VX_{\geq t}$. Its ordinary moments satisfy
	\[
	\E[(VX_{\geq t})^\ell]
	=
	V^\ell\E[X_{\geq t}^{\,\ell}].
	\]
	
	Let
	\[
	M_\ell(t;\boldsymbol{\lambda})
	=
	\E[X_{\geq t}^{\,\ell}],
	\qquad \ell\geq1,
	\]
	where
	$\boldsymbol{\lambda}=(\lambda_1,\ldots,\lambda_T)$
	denotes the allocation size parameters.
	We suppress these arguments when they are clear from
	the context.
	
	In the general mixed-moment representation, take
	\[
	B_1=\cdots=B_\ell=\mathcal B_t.
	\]
	The admissible membership matrices then become
	\begin{equation}
		\mathcal H_{\geq t}^{(\ell)}
		=
		\left\{
		H\in\{0,1\}^{T\times\ell}:
		\sum_{r=1}^{T}H_{rj}\geq t,\quad
		1\leq j\leq\ell
		\right\}.
		\label{eq:ts-matrices}
	\end{equation}
	
	For a polynomial $F$ in $\ell$ variables, define the
	threshold coefficient operator
	\begin{equation}
		\mathcal T_t^{(\ell)}F
		=
		\sum_{k_1=t}^{T}\cdots\sum_{k_\ell=t}^{T}
		[u_1^{k_1}\cdots u_\ell^{k_\ell}]F.
		\label{eq:ts-operator}
	\end{equation}
	
	\begin{corollary}[Arbitrary-order threshold moments]
		\label{cor:ts-arbitrary}
		
		For independent allocations with possibly different
		size parameters,
		\begin{equation}
			\boxed{
				M_\ell(t;\boldsymbol{\lambda})
				=
				\int_{M^\ell}
				\mathcal T_t^{(\ell)}
				\left[
				\prod_{r=1}^{T}g_{r,\bx}(\bu)
				\right]
				\,\muN^{\otimes\ell}(\dd\bx).
			}
			\label{eq:ts-arbitrary}
		\end{equation}
		
		Equivalently, if
		\[
		h_r(S;\bx)=\Prob(\{j:x_j\in A_r\}=S)
		\]
		and $R_r(H)=\{j:H_{rj}=1\}$, then
		\begin{equation}
			\begin{aligned}
				M_\ell(t;\boldsymbol{\lambda})
				={}&
				\int_{M^\ell}
				\sum_{H\in\mathcal H_{\geq t}^{(\ell)}}
				\prod_{r=1}^{T}h_r(R_r(H);\bx)
				\,\muN^{\otimes\ell}(\dd\bx).
			\end{aligned}
			\label{eq:ts-membership}
		\end{equation}
		
		For identically distributed allocations with common
		size parameter $\lambda$,
		\begin{equation}
			\boxed{
				M_\ell(t;\lambda)
				=
				\int_{M^\ell}
				\mathcal T_t^{(\ell)}
				\left[g_{\bx}(\bu)^T\right]
				\,\muN^{\otimes\ell}(\dd\bx).
			}
			\label{eq:ts-identical}
		\end{equation}
		
	\end{corollary}
	
	\begin{proof}
		Apply the general membership representation of
		\cref{sec:representation} with every occupancy class
		equal to $\mathcal B_t$.
		For identical allocation laws, the row generating
		functions coincide.
	\end{proof}
	
	For a fixed test configuration, the row generating
	functions are obtained from the multi-point containment
	probabilities through
	\[
	g_{r,\bx}(\bu)
	=
	\sum_{J\subseteq[\ell]}
	\tau_r(J;\bx)
	\prod_{j\in J}(u_j-1),
	\qquad
	\tau_r(\varnothing;\bx)=1.
	\]
	
	Thus heterogeneous and identical allocation sizes use
	the same admissible membership matrices.
	Only the row probabilities change.
	
	For $t=T$, every row must contain all test points,
	and the formula simplifies to
	\begin{equation}
		\E[X_T^\ell]
		=
		\int_{M^\ell}
		\prod_{r=1}^{T}\tau_r([\ell];\bx)
		\,\muN^{\otimes\ell}(\dd\bx).
		\label{eq:ts-terminal-all}
	\end{equation}
	
	For intermediate thresholds, different rows may cover
	different subsets of the test configuration.
	Consequently, the calculation generally requires the
	containment probabilities of several subsets, rather
	than only the common containment probability of all
	test points.
	
	\subsection{First and second moments}
	\label{subsec:ts-second}
	
	Suppose that each allocation is inclusion-balanced,
	with
	\[
	\Prob(x\in A_r)=p_r
	\]
	for $\muN$-almost every $x$.
	Write
	\[
	\bp=(p_1,\ldots,p_T),
	\qquad
	q_r(x,y)=\Prob(x,y\in A_r).
	\]
	
	\paragraph{First moment.}
	
	The first moment is the Poisson--binomial tail
	\begin{equation}
		\boxed{
			M_1
			=
			B_t(\bp)
			:=
			\sum_{k=t}^{T}[u^k]
			\prod_{r=1}^{T}(1-p_r+p_ru).
		}
		\label{eq:ts-mean}
	\end{equation}
	
	For identical allocations,
	\begin{equation}
		M_1
		=
		B_{T,t}(p)
		:=
		\sum_{k=t}^{T}
		\binom{T}{k}p^k(1-p)^{T-k}.
		\label{eq:ts-binomial}
	\end{equation}
	
	In particular, the first moment depends only on the
	individual one-point inclusion probabilities.
	
	\paragraph{Second moment.}
	
	For two test points, the four membership probabilities
	of allocation $r$ are
	\[
	1-2p_r+q_r,\qquad
	p_r-q_r,\qquad
	p_r-q_r,\qquad
	q_r.
	\]
	
	The specialization of the common two-point formula in
	\cref{sec:geometry} to $B=C=\mathcal B_t$ gives
	the threshold polynomial
	\begin{equation}
		\begin{aligned}
			\Phi_t(\bp,\mathbf q)
			={}&
			\sum_{a=t}^{T}\sum_{b=t}^{T}[u^av^b]\\
			&{}\times
			\prod_{r=1}^{T}
			\bigl[
			1-2p_r+q_r+(p_r-q_r)(u+v)+q_ruv
			\bigr].
		\end{aligned}
		\label{eq:ts-phi}
	\end{equation}
	
	Hence
	\begin{equation}
		M_2
		=
		\int_{M^2}
		\Phi_t(\bp,\mathbf q(x,y))
		\,\muN(\dd x)\muN(\dd y).
		\label{eq:ts-second}
	\end{equation}
	
	If the two-point probabilities depend on a relative
	configuration $\xi=\xi(x,y)$, let
	\[
	\nu_2=\xi_*(\muN\otimes\muN)
	\]
	be its probability law on $\Omega_2$.
	Then
	\begin{equation}
		\boxed{
			M_2
			=
			\int_{\Omega_2}
			\Phi_t(\bp,\mathbf q(\xi))
			\,\nu_2(\dd\xi).
		}
		\label{eq:ts-reduced}
	\end{equation}
	
	The variance follows from
	\begin{equation}
		\boxed{
			\Var(X_{\geq t})
			=
			M_2-B_t(\bp)^2.
		}
		\label{eq:ts-variance}
	\end{equation}
	
	For homogeneous models, the relative configuration
	may be an orbit invariant.
	For clipped observation windows, a displacement-based
	kernel can still give a relative-coordinate reduction
	even when translations do not preserve the entire
	observation window.
	
	\paragraph{Identical allocation sizes.}
	
	For $p_r=p$ and $q_r=q$, the threshold polynomial
	becomes
	\begin{equation}
		\Phi_{T,t}(p,q)
		=
		\sum_{a=t}^{T}\sum_{b=t}^{T}
		[u^av^b]
		\bigl[
		1-2p+q+(p-q)(u+v)+quv
		\bigr]^T.
		\label{eq:ts-identical-phi}
	\end{equation}
	
	An equivalent multinomial expression is
	\begin{equation}
		\begin{aligned}
			\Phi_{T,t}(p,q)
			={}&
			\sum_{\substack{
					a,b,c,d\geq0\\
					a+b+c+d=T\\
					a+c\geq t,\ b+c\geq t}}
			\frac{T!}{a!b!c!d!}
			(p-q)^{a+b}q^c(1-2p+q)^d.
		\end{aligned}
		\label{eq:ts-multinomial}
	\end{equation}
	
	Here $a,b,c,d$ count allocations hitting only the first
	point, only the second point, both points and neither
	point, respectively.
	
	\paragraph{Boundary thresholds.}
	
	The union and common-intersection cases give
	\begin{align}
		\Phi_1(\bp,\mathbf q)
		&=
		1-2\prod_{r=1}^{T}(1-p_r)
		+\prod_{r=1}^{T}(1-2p_r+q_r),
		\label{eq:ts-union}\\
		\Phi_T(\bp,\mathbf q)
		&=
		\prod_{r=1}^{T}q_r.
		\label{eq:ts-terminal}
	\end{align}
	
	More generally,
	\[
	\Phi_t(\bp,\bp)=B_t(\bp),
	\qquad
	\Phi_t(\bp,\bp^{\circ2})=B_t(\bp)^2,
	\]
	where $\bp^{\circ2}=(p_1^2,\ldots,p_T^2)$.
	These identities correspond to identical and
	independent test-point memberships, respectively.
	
	\paragraph{Three allocations and double coverage.}
	
	For the numerical comparison below, let $T=3$ and
	$t=2$. Then
	\[
	X_{\geq2}=X_2+X_3
	\]
	and
	\begin{equation}
		B_2(\bp)
		=
		p_1p_2+p_1p_3+p_2p_3-2p_1p_2p_3.
		\label{eq:ts-three-mean}
	\end{equation}
	
	The second-order threshold polynomial is
	\begin{equation}
		\begin{aligned}
			\Phi_2(\bp,\mathbf q)
			={}&
			q_1q_2+q_1q_3+q_2q_3-2q_1q_2q_3\\
			&+2q_1(p_2-q_2)(p_3-q_3)\\
			&+2q_2(p_1-q_1)(p_3-q_3)\\
			&+2q_3(p_1-q_1)(p_2-q_2).
		\end{aligned}
		\label{eq:ts-three-phi}
	\end{equation}
	
	For identical allocations,
	\begin{align}
		B_{3,2}(p)
		&=3p^2-2p^3,
		\label{eq:ts-three-identical-mean}\\
		\Phi_{3,2}(p,q)
		&=3q^2-2q^3+6q(p-q)^2
		\notag\\
		&=6p^2q+(3-12p)q^2+4q^3.
		\label{eq:ts-three-identical}
	\end{align}
	
	Putting
	\[
	I_j=\int_{\Omega_2}q(\xi)^j\,\nu_2(\dd\xi),
	\]
	we obtain
	\begin{equation}
		\boxed{
			M_2=6p^2I_1+(3-12p)I_2+4I_3.
		}
		\label{eq:ts-three-integrals}
	\end{equation}
	
	For independent identically distributed allocations,
	\[
	I_j
	=
	\E\left[
	\muN(A_1\cap\cdots\cap A_j)^2
	\right].
	\]
	Thus an intermediate-threshold second moment can also
	be expressed through terminal-class second moments
	of different allocation counts.
	
	\subsection{Geometric inputs for seven spaces}
	\label{subsec:ts-geometry}
	
	We now apply the same threshold polynomial to seven
	allocation models. The geometric inputs are those
	developed in \cref{sec:geometry}, supplemented by
	the three-sphere and causal-diamond calculations below.
	
	\paragraph{Euclidean balls.}
	
	Let $M=B^d(R)$, where $d=1,2,3$, and let
	\[
	A_r=B^d(C_r,a_r)\cap B^d(R),
	\qquad
	C_r\sim\operatorname{Unif}(B^d(R+a_r)).
	\]
	Here $a_r$ denotes the untrimmed radius.
	For $d=1$, this is the clipped-interval model with
	observation length $2R$ and untrimmed interval length
	$2a_r$, up to translation of coordinates.
	
	Writing
	\[
	\kappa_d=\frac{\pi^{d/2}}{\Gamma(1+d/2)},
	\]
	the multi-point containment probability for nonempty
	$J$ is
	\begin{equation}
		\tau_r^{B^d}(J;\bx)
		=
		\frac{
			\operatorname{Vol}_d
			\left(\bigcap_{j\in J}B^d(x_j,a_r)\right)
		}{\kappa_d(R+a_r)^d}.
		\label{eq:ts-ball-multi}
	\end{equation}
	
	Together with \cref{eq:ts-arbitrary}, this specifies
	every ordinary threshold moment.
	
	For $0\leq s\leq1$, put
	\[
	J_d(s)
	=
	I_{1-s^2}\left(\frac{d+1}{2},\frac12\right),
	\]
	where $I_x$ denotes the regularized incomplete beta
	function. Set $J_d(s)=0$ for $s\geq1$.
	The elementary forms are
	\begin{equation}
		\begin{aligned}
			J_1(s)&=1-s,\\
			J_2(s)&=\frac{2}{\pi}
			\left(\arccos s-s\sqrt{1-s^2}\right),\\
			J_3(s)&=1-\frac32s+\frac12s^3.
		\end{aligned}
		\label{eq:ts-J}
	\end{equation}
	
	For $\rho=\|x-y\|$,
	\begin{equation}
		p_r=\left(\frac{a_r}{R+a_r}\right)^d,
		\qquad
		q_r(\rho)=p_rJ_d\left(\frac{\rho}{2a_r}\right).
		\label{eq:ts-ball-pq}
	\end{equation}
	
	The distance density is
	\[
	w_{d,R}(\rho)
	=
	\frac{d\rho^{d-1}}{R^d}
	J_d\left(\frac{\rho}{2R}\right),
	\qquad 0\leq\rho\leq2R.
	\]
	
	It follows that
	\begin{equation}
		\boxed{
			M_2^{B^d}
			=
			\int_0^{2R}
			\Phi_t(\bp,\mathbf q(\rho))
			w_{d,R}(\rho)\,\dd\rho.
		}
		\label{eq:ts-ball-second}
	\end{equation}
	
	For $d=1,3$, the integrands are piecewise polynomial.
	Splitting the integration interval at the relevant
	distances $2a_r$ permits finite piecewise-polynomial
	integration.
	
	\paragraph{Spherical spaces.}
	
	Let $M=\Sphere^d$ be the unit sphere with normalized
	surface measure, where $d=1,2,3$.
	Place independent spherical caps
	\[
	A_r=C_{\alpha_r}(U_r),
	\qquad
	U_r\sim\operatorname{Unif}(\Sphere^d),
	\]
	where
	\[
	C_\alpha(u)
	=
	\{x\in\Sphere^d:u^\top x\geq\cos\alpha\}.
	\]
	
	The multi-point containment probability is
	\begin{equation}
		\tau_r^{\Sphere^d}(J;\bx)
		=
		\frac{
			\sigma_d\left(
			\bigcap_{j\in J}C_{\alpha_r}(x_j)
			\right)
		}{\sigma_d(\Sphere^d)}.
		\label{eq:ts-sphere-multi}
	\end{equation}
	
	Let
	\[
	c_d=
	\frac{\Gamma((d+1)/2)}
	{\sqrt{\pi}\,\Gamma(d/2)}.
	\]
	The one-point probability and angular-distance
	density are
	\begin{equation}
		P_d(\alpha)
		=
		c_d\int_0^\alpha\sin^{d-1}s\,\dd s,
		\qquad
		f_d(\theta)=c_d\sin^{d-1}\theta.
		\label{eq:ts-sphere-density}
	\end{equation}
	
	Explicitly,
	\begin{equation}
		\begin{aligned}
			P_1(\alpha)&=\frac{\alpha}{\pi},\\
			P_2(\alpha)&=\frac{1-\cos\alpha}{2},\\
			P_3(\alpha)&=
			\frac{\alpha-\sin\alpha\cos\alpha}{\pi}.
		\end{aligned}
		\label{eq:ts-sphere-p}
	\end{equation}
	
	Write $Q_d(\alpha,\theta)$ for the normalized
	intersection measure of two caps of angular radius
	$\alpha$ whose centres have angular separation $\theta$.
	
	For $\Sphere^1$, the circular-arc formula in
	\cref{sec:geometry}, with circumference $2\pi$ and
	arc length $2\alpha$, gives
	\[
	Q_1(\alpha,\theta)
	=
	\frac{(2\alpha-\theta)_+
		+(2\alpha-2\pi+\theta)_+}{2\pi}.
	\]
	
	For $\Sphere^2$, $Q_2$ is the spherical-lens kernel
	in \cref{sec:geometry}.
	For $0<\alpha\leq\pi/2$ and $0<\theta<2\alpha$,
	\[
	Q_2(\alpha,\theta)
	=
	\frac{2\pi-2\psi-4\phi\cos\alpha}{4\pi},
	\]
	where
	\[
	\phi=\arccos\left(
	\cot\alpha\tan\frac{\theta}{2}\right),
	\qquad
	\psi=\arccos\left(
	\frac{\cos\theta-\cos^2\alpha}{\sin^2\alpha}
	\right).
	\]
	
	For $\Sphere^3$, in the same parameter range,
	the corresponding kernel is
	\begin{equation}
		\boxed{
			Q_3(\alpha,\theta)
			=
			\frac{
				\alpha-\theta/2-\sin\alpha\cos\alpha
				+\cos^2\alpha\tan(\theta/2)
			}{\pi}.
		}
		\label{eq:ts-s3-q}
	\end{equation}
	
	Indeed, the orthogonal projection of a uniform point
	of $\Sphere^3$ onto the plane spanned by the two cap
	centres is uniform on the unit disk.
	Putting $h=\theta/2$ and $c=\cos\alpha$, polar
	coordinates about the angular bisector give
	\[
	Q_3(\alpha,\theta)
	=
	\frac{1}{\pi}
	\int_h^\alpha
	\left(1-\frac{c^2}{\cos^2 u}\right)\dd u.
	\]
	Evaluation gives \cref{eq:ts-s3-q}.
	
	For $d=2,3$ and $\alpha\leq\pi/2$, set
	\[
	Q_d(\alpha,0)=P_d(\alpha),
	\qquad
	Q_d(\alpha,\theta)=0
	\quad\text{for }\theta\geq2\alpha.
	\]
	For larger caps, complementation gives
	\[
	Q_d(\alpha,\theta)
	=
	2P_d(\alpha)-1+Q_d(\pi-\alpha,\theta).
	\]
	
	Putting
	\[
	p_r=P_d(\alpha_r),
	\qquad
	q_r(\theta)=Q_d(\alpha_r,\theta),
	\]
	we obtain
	\begin{equation}
		\boxed{
			M_2^{\Sphere^d}
			=
			\int_0^\pi
			\Phi_t(\bp,\mathbf q(\theta))
			c_d\sin^{d-1}\theta\,\dd\theta.
		}
		\label{eq:ts-sphere-second}
	\end{equation}
	
	Thus all six Euclidean and spherical models admit
	one-dimensional second-moment integrals.
	
	\paragraph{Causal diamonds in Minkowski spacetime.}
	
	The measure-space representation also applies beyond
	the Riemannian setting.
	
	In four-dimensional Minkowski spacetime
	$\mathbb M^{1,3}$, in units with $c=1$, consider the
	causal diamond
	\begin{equation}
		\mathcal D_a
		=
		\{(s,x)\in\R\times\R^3:
		|s|+\|x\|\leq a\}.
		\label{eq:ts-diamond}
	\end{equation}
	
	Its spacetime volume is
	\begin{equation}
		V(a)=
		\int_{-a}^{a}
		\frac{4\pi}{3}(a-|s|)^3\,\dd s
		=
		\frac{2\pi}{3}a^4.
		\label{eq:ts-diamond-volume}
	\end{equation}
	
	Take $M=\mathcal D_R$ with normalized spacetime volume
	and let
	\[
	A_r=(C_r+\mathcal D_{a_r})\cap\mathcal D_R,
	\qquad
	C_r\sim\operatorname{Unif}(\mathcal D_{R+a_r}).
	\]
	
	All diamonds have a common time-axis orientation.
	The finite observation window and placement law select
	a common inertial frame; full Lorentz invariance of the
	allocation law is not assumed.
	
	Central symmetry and the identity
	\[
	\mathcal D_R+\mathcal D_a=\mathcal D_{R+a}
	\]
	give, for nonempty $J$,
	\begin{equation}
		\tau_r^{\mathcal D}(J;\bx)
		=
		\frac{
			\operatorname{Vol}_4
			\left(
			\bigcap_{j\in J}
			(x_j+\mathcal D_{a_r})
			\right)
		}{V(R+a_r)}.
		\label{eq:ts-diamond-multi}
	\end{equation}
	
	For two events, let
	\[
	\rho=\|\mathbf x_1-\mathbf x_2\|,
	\qquad
	\delta=|s_1-s_2|,
	\]
	and define
	\[
	L_a(\rho,\delta)=
	\operatorname{Vol}_4
	\left(
	\mathcal D_a\cap
	((\delta,\rho e_1)+\mathcal D_a)
	\right).
	\]
	
	The one- and two-point probabilities are
	\begin{equation}
		p_r=\left(\frac{a_r}{R+a_r}\right)^4,
		\qquad
		q_r(\rho,\delta)
		=
		\frac{L_{a_r}(\rho,\delta)}{V(R+a_r)}.
		\label{eq:ts-diamond-pq}
	\end{equation}
	
	Write $h=2a-\rho-\delta$ and
	\[
	\begin{aligned}
		F_a(\rho,\delta)
		={}&
		\delta\{\rho^2+2\rho(2a-\delta)-\delta^2\}\\
		&+(\rho^2-\delta^2)h+\frac{\rho h^2}{2}.
	\end{aligned}
	\]
	
	The explicit intersection volume is
	\begin{equation}
		L_a(\rho,\delta)
		=
		\begin{cases}
			0,
			&h\leq0,\\[1mm]
			\displaystyle
			\frac{\pi}{24}
			\bigl[(2a-\delta)^2-\rho^2\bigr]^2,
			&h>0,\ \rho\leq\delta,\\[2mm]
			\displaystyle
			\frac{\pi h^2}{12\rho}F_a(\rho,\delta),
			&h>0,\ \rho>\delta.
		\end{cases}
		\label{eq:ts-diamond-overlap}
	\end{equation}
	The derivation is given in
	\cref{app:diamond-overlap}.
	
	The relative-configuration density is
	\begin{equation}
		w_R^{\mathcal D}(\rho,\delta)
		=
		\frac{8\pi\rho^2L_R(\rho,\delta)}{V(R)^2},
		\label{eq:ts-diamond-density}
	\end{equation}
	on
	\[
	\Omega_R=
	\{(\rho,\delta):
	\rho,\delta\geq0,\quad\rho+\delta\leq2R\}.
	\]
	
	Indeed, the displacement density is proportional to
	the overlap volume of the observation window and its
	translate. The factor $8\pi\rho^2$ accounts for the
	spatial directions and both signs of the temporal
	displacement.
	
	Consequently,
	\begin{equation}
		\boxed{
			\begin{aligned}
				M_2^{\mathcal D}
				={}&
				\int_0^{2R}\int_0^{2R-\delta}
				\Phi_t(\bp,\mathbf q(\rho,\delta))\\
				&{}\times
				\frac{8\pi\rho^2L_R(\rho,\delta)}{V(R)^2}
				\,\dd\rho\,\dd\delta.
			\end{aligned}
		}
		\label{eq:ts-diamond-second}
	\end{equation}
	
	An eight-dimensional pair-configuration integral
	is therefore reduced to a two-dimensional integral.
	
	\begin{table}[htbp]
		\centering
		\caption{Geometric inputs to the common threshold
			second-moment formula. The final column gives the
			dimension of the reduced pair-configuration integral.}
		\label{tab:ts-inputs}
		
		\small
		\renewcommand{\arraystretch}{1.45}
		\setlength{\tabcolsep}{4pt}
		
		\begin{tabular*}{\linewidth}
			{@{\extracolsep{\fill}}llllc@{}}
			\toprule
			
			Space
			& $p_r$
			& $q_r$
			& Configuration density
			& Dim.\\
			
			\midrule
			
			$B^1$
			& $\dfrac{a_r}{R+a_r}$
			& $p_rJ_1(\rho/(2a_r))$
			& $w_{1,R}(\rho)$
			& 1\\
			
			$\Sphere^1$
			& $\dfrac{\alpha_r}{\pi}$
			& $Q_1(\alpha_r,\theta)$
			& $1/\pi$
			& 1\\
			
			$B^2$
			& $\left(\dfrac{a_r}{R+a_r}\right)^2$
			& $p_rJ_2(\rho/(2a_r))$
			& $w_{2,R}(\rho)$
			& 1\\
			
			$\Sphere^2$
			& $\dfrac{1-\cos\alpha_r}{2}$
			& $Q_2(\alpha_r,\theta)$
			& $\sin\theta/2$
			& 1\\
			
			$B^3$
			& $\left(\dfrac{a_r}{R+a_r}\right)^3$
			& $p_rJ_3(\rho/(2a_r))$
			& $w_{3,R}(\rho)$
			& 1\\
			
			$\Sphere^3$
			& $P_3(\alpha_r)$
			& $Q_3(\alpha_r,\theta)$
			& $2\sin^2\theta/\pi$
			& 1\\
			
			$\mathcal D_R$
			& $\left(\dfrac{a_r}{R+a_r}\right)^4$
			& $\dfrac{L_{a_r}(\rho,\delta)}{V(R+a_r)}$
			& $w_R^{\mathcal D}(\rho,\delta)$
			& 2\\
			
			\bottomrule
		\end{tabular*}
	\end{table}
	
	\Cref{tab:ts-inputs} summarizes the second-order
	inputs. For higher moments, the corresponding
	multi-point kernels are given by
	\cref{eq:ts-ball-multi,eq:ts-sphere-multi,
		eq:ts-diamond-multi}.
	
	The threshold membership constraints remain unchanged
	when passing from one geometry to another.
	
	\subsection{Threshold-specific evaluation and variance structure}
	\label{subsec:ts-evaluation}
	
	\paragraph{Truncated depth recursion.}
	
	The general coefficient recursion simplifies for a
	threshold class. Once a test column reaches depth $t$,
	its exact subsequent depth is irrelevant to the
	threshold event.
	
	At order $\ell$, the state space can therefore be
	reduced to
	\[
	\{0,1,\ldots,t\}^{\ell}.
	\]
	
	Let $\pi_r(\mathbf d)$ denote the probability of the
	truncated depth vector $\mathbf d$ after the first
	$r$ allocations.
	Starting from $\pi_0(\mathbf0)=1$, with all other
	initial entries zero, the recursion is
	\begin{equation}
		\pi_r(\mathbf d')
		=
		\sum_{\substack{
				\mathbf d,S:\\
				\min(\mathbf d+\ind_S,t)=\mathbf d'}}
		\pi_{r-1}(\mathbf d)h_r(S;\bx),
		\label{eq:ts-dp}
	\end{equation}
	where the minimum is componentwise and $\ind_S$
	is the incidence vector of $S$.
	
	The required conditional joint threshold probability
	is $\pi_T(t,\ldots,t)$.
	Given the row probabilities and precomputed state
	transitions, a direct implementation uses at most
	\[
	O\bigl(T2^\ell(t+1)^\ell\bigr)
	\]
	arithmetic operations and
	$O((t+1)^\ell)$ working storage, excluding the
	transition tables.
	
	This truncation is particular to threshold events
	and need not preserve arbitrary exact-depth classes.
	
	\paragraph{Threshold variance components.}
	
	The covariance representation of
	\cref{sec:fluctuations} gives a useful specialization
	for interpreting the geometric comparisons.
	
	Put
	\[
	c_r(x,y)=q_r(x,y)-p_r^2.
	\]
	For a nonempty subset $J\subseteq[T]$, define
	\begin{equation}
		C_J=
		\int_{M^2}
		\prod_{r\in J}c_r(x,y)
		\,\muN(\dd x)\muN(\dd y).
		\label{eq:ts-CJ}
	\end{equation}
	
	Since $B_t(\bp)$ is multilinear in the individual
	inclusion probabilities, write
	\[
	b_J(\bp)
	=
	\frac{\partial^{|J|}B_t(\bp)}
	{\prod_{r\in J}\partial p_r}.
	\]
	
	The threshold variance then has the representation
	\begin{equation}
		\boxed{
			\Var(X_{\geq t})
			=
			\sum_{\varnothing\ne J\subseteq[T]}
			b_J(\bp)^2C_J.
		}
		\label{eq:ts-decomposition}
	\end{equation}
	
	Indeed, with
	\[
	Z_r(x)=\ind_{\{x\in A_r\}}-p_r,
	\]
	the multilinear expansion of the threshold indicator
	about $\bp$ is
	\[
	\ind_{\{D(x)\geq t\}}-B_t(\bp)
	=
	\sum_{\varnothing\ne J\subseteq[T]}
	b_J(\bp)\prod_{r\in J}Z_r(x).
	\]
	For
	\[
	W_J=\int_M\prod_{r\in J}Z_r(x)\,\muN(\dd x),
	\]
	independence and centering give
	\[
	\E[W_JW_K]=0\quad(J\ne K),
	\qquad
	\E[W_J^2]=C_J.
	\]
	Integration and orthogonality yield
	\cref{eq:ts-decomposition}.
	
	Every $C_J$ is therefore nonnegative, and
	\begin{equation}
		C_{\{r\}}=\Var(\muN(A_r)).
		\label{eq:ts-singleton}
	\end{equation}
	
	The singleton coefficients also have the interpretation
	\[
	b_{\{r\}}(\bp)
	=
	\Prob\left(
	\sum_{s\ne r}Y_s=t-1
	\right),
	\]
	where the $Y_s$ are independent Bernoulli variables
	with parameters $p_s$.
	They measure the probability that allocation $r$
	changes the threshold status of a test point.
	
	For three identically distributed allocations and
	threshold two, writing $c(x,y)=q(x,y)-p^2$, we obtain
	\begin{equation}
		\begin{aligned}
			\Var(X_{\geq2})
			={}&
			12p^2(1-p)^2\Var(\muN(A))\\
			&+3(1-2p)^2
			\int_{M^2}c(x,y)^2
			\,\muN(\dd x)\muN(\dd y)\\
			&+4\int_{M^2}c(x,y)^3
			\,\muN(\dd x)\muN(\dd y).
		\end{aligned}
		\label{eq:ts-three-decomposition}
	\end{equation}
	
	The singleton terms vanish for fixed-measure
	allocations such as spherical caps of prescribed
	angular radius. They generally do not vanish for
	allocations clipped by Euclidean or causal-diamond
	windows.
	
	The remaining terms describe interactions among the
	spatial inclusion processes of different allocations.
	
	\subsection{Matched-marginal numerical experiments}
	\label{subsec:ts-experiments}
	
	We compare the seven geometric models at
	\[
	T=3,\qquad t=2,\qquad R=1.
	\]
	
	Two configurations of one-point inclusion probabilities
	are considered:
	\begin{align*}
		\bp_{\mathrm{het}}&=(0.25,0.35,0.45),\\
		\bp_{\mathrm{eq}}&=(0.35,0.35,0.35).
	\end{align*}
	
	The geometric size parameters are chosen separately
	in each model so that the individual inclusion
	probabilities are matched across spaces within each
	configuration.
	
	For Euclidean balls, the corresponding radii are
	\begin{equation}
		a_r=R\frac{p_r^{1/d}}{1-p_r^{1/d}}.
		\label{eq:ts-ball-inversion}
	\end{equation}
	For spherical caps, the angular radii satisfy
	\[
	P_d(\alpha_r)=p_r.
	\]
	For causal diamonds, the temporal half-heights are
	\begin{equation}
		a_r=R\frac{p_r^{1/4}}{1-p_r^{1/4}}.
		\label{eq:ts-diamond-inversion}
	\end{equation}
	
	The common theoretical means are
	\begin{equation}
		M_1^{\mathrm{het}}=0.27875,
		\qquad
		M_1^{\mathrm{eq}}=0.28175.
		\label{eq:ts-matched-means}
	\end{equation}
	
\paragraph{Matching the expected occupancy spectrum.}

Matching the individual one-point inclusion probabilities
across the seven models fixes more than the expected
threshold measure.

Since the allocations are independent and each
one-point inclusion probability is spatially constant
in the models considered here, the expected occupancy
spectrum is determined by
\[
\sum_{k=0}^{3}\E X_k\,z^k
=
\prod_{i=1}^{3}(1-p_i+p_i z).
\]

For the heterogeneous configuration,
with individual inclusion probabilities
$(0.25,0.35,0.45)$, this gives
\[
\begin{aligned}
	&(\E X_0,\E X_1,\E X_2,\E X_3)\\
	&\qquad =
	(0.268125,0.453125,0.239375,0.039375).
\end{aligned}
\]

For the identical-size configuration,
with individual inclusion probabilities
$(0.35,0.35,0.35)$, the corresponding spectrum is
\[
\begin{aligned}
	&(\E X_0,\E X_1,\E X_2,\E X_3)\\
	&\qquad =
	(0.274625,0.443625,0.238875,0.042875).
\end{aligned}
\]

Consequently, within each configuration, the geometric
comparison controls the entire expected occupancy
spectrum rather than only the mean of a single
threshold measure.

Both configurations also satisfy
\[
\sum_{i=1}^{3}p_i
=
\sum_{k=0}^{3}k\,\E X_k
=
1.05.
\]
Nevertheless, their expected double-coverage fractions
are different.

\paragraph{Effect of symmetric heterogeneity.}

For $T=3$ and $t=2$, the threshold polynomial is
\[
B_2(p_1,p_2,p_3)
=
p_1p_2+p_1p_3+p_2p_3-2p_1p_2p_3.
\]

A symmetric perturbation of the individual
inclusion probabilities therefore gives
\begin{equation}
	\boxed{
		B_2(p-\varepsilon,p,p+\varepsilon)
		=
		3p^2-2p^3-(1-2p)\varepsilon^2.
	}
	\label{eq:ts-symmetric-perturbation}
\end{equation}
Here $0\leq p\leq1$ and
$p\pm\varepsilon\in[0,1]$.

Thus, even when the average individual inclusion
probability remains fixed, the mean double-coverage
fraction can change.
For $p<1/2$, a nonzero symmetric perturbation lowers
this mean; for $p>1/2$, it increases the mean.
At $p=1/2$, the mean is unchanged.

For the parameters examined here,
$p=0.35$ and $\varepsilon=0.10$, so that
\[
\begin{aligned}
	&B_2(p,p,p)
	-
	B_2(p-\varepsilon,p,p+\varepsilon)\\
	&\qquad =
	(1-2p)\varepsilon^2
	=
	0.003.
\end{aligned}
\]

This difference is independent of the underlying
geometry under the one-point inclusion assumptions
of the present comparison.
	
	\paragraph{Deterministic second moments.}
	
	The second moments were evaluated by deterministic
	quadrature of
	\cref{eq:ts-ball-second,eq:ts-sphere-second,
		eq:ts-diamond-second}.
	
	The radial and angular integration intervals were
	split at the relevant overlap boundaries.
	For the causal model, the transformation
	\[
	u=\rho+\delta,
	\qquad
	v=\frac{\rho}{\rho+\delta}
	\]
	maps the interior of the triangular integration region
	to the interior of $[0,2R]\times[0,1]$, with
	\[
	\rho=uv,\qquad
	\delta=u(1-v),\qquad
	\dd\rho\,\dd\delta=u\,\dd u\,\dd v.
	\]
	The boundary $\rho=\delta$ becomes $v=1/2$,
	while the allocation-overlap boundaries become
	$u=2a_r$.
	
	\paragraph{Randomized membership calculation.}
	
	For each outer test configuration, the membership-pattern
	probabilities were estimated from independently sampled
	allocation centres for each row.
	
	The membership sum in \cref{eq:ts-membership} is
	multilinear in these row probabilities.
	Consequently, independent empirical row estimation
	preserves unbiasedness:
	\[
	\E\left[
	\prod_{r=1}^{T}\widehat h_r(R_r(H);\bx)
	\,\middle|\,\bx
	\right]
	=
	\prod_{r=1}^{T}h_r(R_r(H);\bx).
	\]
	
	Independent row samples were used also for identical
	allocation sizes. Reusing a single empirical row in a
	power of the row generating function would not
	generally preserve unbiasedness.
	
	The resulting threshold probabilities were evaluated
	by \cref{eq:ts-dp} and averaged over independent outer
	configurations.
	
	\paragraph{Independent deployment simulation.}
	
	An independent calculation first generates a complete
	random deployment.
	Let $Z$ denote the number of threshold-covered points
	among $K$ independent uniform test points.
	Conditional on the deployment,
	\[
	Z\mid A_1,\ldots,A_T
	\sim\operatorname{Binomial}(K,X_{\geq t}).
	\]
	
	Hence, for $1\leq\ell\leq K$,
	\begin{equation}
		\boxed{
			\E\left[
			\frac{\fall{Z}{\ell}}{\fall{K}{\ell}}
			\right]
			=
			\E[X_{\geq t}^{\,\ell}].
		}
		\label{eq:ts-unbiased}
	\end{equation}
	
	This estimator avoids the finite-probe bias of
	$(Z/K)^\ell$ and does not use the analytic pair kernels
	or the membership recursion.
	
	\paragraph{An analytic variance check for the first-moment
		deployment estimator.}
	
	For $\ell=1$, let $Z_i$ be the number of threshold-covered
	points among the $K$ test points in deployment $i$, and
	let $X_i$ be the threshold-covered fraction in that
	deployment. For $N$ independent deployments,
	\[
	\widehat M_1^{\mathrm{dir}}
	=
	\frac1N\sum_{i=1}^{N}\frac{Z_i}{K}.
	\]
	Conditional on the deployment,
	\[
	Z_i\mid X_i\sim\operatorname{Binomial}(K,X_i).
	\]
	Writing $M_1=\E[X_{\geq t}]$ and
	$M_2=\E[X_{\geq t}^2]$, the law of total variance gives
	\begin{equation}
		\boxed{
			\Var(\widehat M_1^{\mathrm{dir}})
			=
			\frac1N
			\left[
			M_2-M_1^2+\frac{M_1-M_2}{K}
			\right].
		}
		\label{eq:ts-direct-variance}
	\end{equation}
	The first term in brackets is variation across random
	deployments. The second is the additional variation
	from using finitely many test points per deployment.
	This identity provides an analytic reference for the
	first-moment standard errors reported below.
	
	\paragraph{Simulation parameters.}
	
	The random seed was $20261228$.
	For each space and size configuration, the membership
	calculation used $3000$ independent outer configurations
	and $128$ independently sampled centres per allocation
	and configuration.
	
	The deployment calculation used $20000$ independent
	deployments, each with $128$ independent test points.
	
	The first moment in \cref{tab:ts-moments} is analytic.
	The second moment is obtained by deterministic
	quadrature, and the variance is computed from these
	two moments. The third and fourth moments are randomized
	evaluations of the membership formula.
	
	The reported Monte Carlo standard errors are based on
	independent outer configurations.
	
	\begin{table}[htbp]
		\centering
		\caption{Threshold occupancy moments on seven geometric
			spaces for $T=3$, $t=2$ and $R=1$.
			The individual inclusion probabilities are matched
			across spaces within each panel.
			The first moment is analytic and the second moment is
			evaluated by deterministic quadrature.
			The third and fourth moments are randomized membership
			estimates with one Monte Carlo standard error.}
		\label{tab:ts-moments}
		
		\scriptsize
		\renewcommand{\arraystretch}{1.23}
		\setlength{\tabcolsep}{2.5pt}
		
		\begin{tabular*}{\linewidth}
			{@{\extracolsep{\fill}}lrrrrr@{}}
			
			\toprule
			
			Space
			& $M_1$
			& $M_2$
			& $\Var(X_{\geq2})$
			& $\widehat M_3\pm\mathrm{SE}$
			& $\widehat M_4\pm\mathrm{SE}$
			\\
			
			\midrule
			
			\multicolumn{6}{l}{
				\textit{Panel A: Heterogeneous allocations,
					$\bp=(0.25,0.35,0.45)$}}
			\\
			
			\midrule
			
			$B^1$
			& 0.27875
			& 0.11008450
			& 0.03238294
			& $0.050356\pm1.06\times10^{-3}$
			& $0.025605\pm6.78\times10^{-4}$
			\\
			
			$\Sphere^1$
			& 0.27875
			& 0.08550000
			& 0.00779844
			& $0.028512\pm8.75\times10^{-4}$
			& $0.010371\pm4.99\times10^{-4}$
			\\
			
			$B^2$
			& 0.27875
			& 0.14359612
			& 0.06589456
			& $0.092738\pm7.78\times10^{-4}$
			& $0.067027\pm5.91\times10^{-4}$
			\\
			
			$\Sphere^2$
			& 0.27875
			& 0.08181097
			& 0.00410940
			& $0.024856\pm6.32\times10^{-4}$
			& $0.008391\pm3.36\times10^{-4}$
			\\
			
			$B^3$
			& 0.27875
			& 0.16152774
			& 0.08382618
			& $0.116901\pm6.20\times10^{-4}$
			& $0.093924\pm5.21\times10^{-4}$
			\\
			
			$\Sphere^3$
			& 0.27875
			& 0.08038565
			& 0.00268409
			& $0.023177\pm4.86\times10^{-4}$
			& $0.007072\pm2.26\times10^{-4}$
			\\
			
			$\mathcal D_R$
			& 0.27875
			& 0.16766070
			& 0.08995913
			& $0.126034\pm5.63\times10^{-4}$
			& $0.103569\pm4.65\times10^{-4}$
			\\
			
			\midrule
			
			\multicolumn{6}{l}{
				\textit{Panel B: Identical allocation sizes,
					$\bp=(0.35,0.35,0.35)$}}
			\\
			
			\midrule
			
			$B^1$
			& 0.28175
			& 0.10919172
			& 0.02980865
			& $0.048007\pm1.17\times10^{-3}$
			& $0.022305\pm7.77\times10^{-4}$
			\\
			
			$\Sphere^1$
			& 0.28175
			& 0.08575000
			& 0.00636694
			& $0.028624\pm9.59\times10^{-4}$
			& $0.009496\pm5.16\times10^{-4}$
			\\
			
			$B^2$
			& 0.28175
			& 0.14718466
			& 0.06780159
			& $0.096563\pm7.54\times10^{-4}$
			& $0.070515\pm5.86\times10^{-4}$
			\\
			
			$\Sphere^2$
			& 0.28175
			& 0.08258240
			& 0.00319934
			& $0.025286\pm6.55\times10^{-4}$
			& $0.007701\pm3.12\times10^{-4}$
			\\
			
			$B^3$
			& 0.28175
			& 0.16462451
			& 0.08524145
			& $0.118977\pm6.23\times10^{-4}$
			& $0.095747\pm5.03\times10^{-4}$
			\\
			
			$\Sphere^3$
			& 0.28175
			& 0.08143307
			& 0.00205001
			& $0.023935\pm5.23\times10^{-4}$
			& $0.007196\pm2.42\times10^{-4}$
			\\
			
			$\mathcal D_R$
			& 0.28175
			& 0.17042652
			& 0.09104345
			& $0.127068\pm5.53\times10^{-4}$
			& $0.105047\pm4.75\times10^{-4}$
			\\
			
			\bottomrule
			
		\end{tabular*}
		
		\medskip
		
		\begin{minipage}{0.98\linewidth}
			\footnotesize
			The causal-diamond model uses a common time-axis
			orientation in $\mathbb M^{1,3}$.
			Monte Carlo standard errors quantify sampling uncertainty
			and do not include deterministic quadrature error.
		\end{minipage}
		
	\end{table}
	
	\subsection{Numerical verification and geometric comparison}
	\label{subsec:ts-validation}
	
	\paragraph{Numerical consistency.}
	
	For two independent estimates
	$\widehat M_\ell^{(A)}$ and $\widehat M_\ell^{(B)}$,
	define the standardized difference
	\begin{equation}
		z_\ell=
		\frac{
			\widehat M_\ell^{(A)}-\widehat M_\ell^{(B)}
		}{
			\sqrt{\mathrm{SE}_A^2+\mathrm{SE}_B^2}
		}.
		\label{eq:ts-z}
	\end{equation}
	
	For comparison with a deterministic reference, only
	the standard error of the randomized estimate enters
	the denominator.
	
	The two randomized procedures evaluate the same moment
	through different computational paths.
	The membership calculation conditions on the test
	configuration, whereas the deployment calculation
	conditions on complete allocations.
	
	Across seven spaces, two size configurations and four
	moment orders, there were $7\times2\times4=56$
	comparisons between the two randomized procedures.
	The numerical diagnostics are summarized in
	\cref{tab:ts-validation}.
	
	\begin{table}[htbp]
		\centering
		\caption{Numerical consistency checks for the threshold
			moment calculations. Quadrature differences are
			convergence diagnostics rather than certified
			integration-error bounds.}
		\label{tab:ts-validation}
		
		\small
		\renewcommand{\arraystretch}{1.20}
		
		\begin{tabularx}{\linewidth}
			{@{}Y>{\raggedright\arraybackslash}p{0.39\linewidth}@{}}
			
			\toprule
			Check & Result\\
			\midrule
			
			Maximum absolute normalization error of the
			pair-configuration measures
			&
			$7.092\times10^{-10}$
			\\
			
			Maximum second-moment difference between
			the last two quadrature levels
			&
			$6.537\times10^{-9}$
			\\
			
			Identical-size multinomial formula versus
			general threshold recursion
			&
			Maximum difference $1.665\times10^{-16}$
			\\
			
			Causal-diamond intersection formula versus
			independent time-slice integration
			&
			108 configurations;
			maximum normalized difference $2.635\times10^{-16}$
			\\
			
			\midrule
			
			Randomized membership integration versus independent
			deployment simulation, orders one to four
			&
			56 comparisons; $\max|z|=2.862$;
			seven with $|z|>2$ and none with $|z|>3$
			\\
			
			Randomized membership integration versus analytic
			first-moment and deterministic second-moment references
			&
			28 comparisons; $\max|z|=1.967$;
			none with $|z|>2$
			\\
			
			Direct deployment simulation versus analytic
			first-moment and deterministic second-moment references
			&
			28 comparisons; $\max|z|=3.004$;
			four with $|z|>2$ and one with $|z|>3$
			\\
			
			\midrule
			
			Exact two-arc benchmarks, orders one to four
			&
			12 exact reference moments; 12 comparisons per method;
			$\max|z_{\mathrm{MAO}}|=1.378$ and
			$\max|z_{\mathrm{dir}}|=1.539$
			\\
			
			Finite-population enumeration versus
			distinct-label moment formulas
			&
			Eight exact rational equalities
			\\
			
			\bottomrule
		\end{tabularx}
	\end{table}
	
	For the seven-model comparison, all 28 randomized
	membership estimates with analytic first-moment or
	deterministic second-moment references were within two
	estimated standard errors of their reference values.
	For direct deployment simulation, four of the 28
	absolute standardized differences exceeded two.
	The only value above three was $3.004$, for the
	second moment in the heterogeneous $\Sphere^2$ model.
	
	The direct comparison of the two randomized methods
	gave 56 standardized differences through fourth order,
	of which seven exceeded two in absolute value and none
	exceeded three. In the heterogeneous $B^3$ experiment,
	the differences for all four moment orders had the
	same sign, with absolute values from $2.401$ to $2.862$.
	Estimates at different orders reuse simulated deployments
	or test-point configurations, so these exceedance counts
	are diagnostics rather than counts of independent tests.
	
	The two-arc benchmarks use three pairs of prescribed
	normalized lengths: $(1/2,1/2)$, $(1/4,1/2)$ and
	$(2/5,4/5)$. These cover the semicircle case, a case
	with possible disjointness, and a case with a strictly
	positive minimum overlap. For each pair, both randomized
	methods were compared with the exact first four moments
	of the overlap fraction. All 24 estimate-to-reference
	differences were within two estimated standard errors
	of their respective references.
	
	The 108 causal-diamond intersection checks and the
	two-arc benchmarks are separate from the 56 seven-model
	comparisons between randomized methods. The exact
	finite-population checks provide an additional reference
	that does not depend on geometric quadrature.
	
	Together, these checks support the numerical evaluation
	of the first four threshold moments for the configurations
	examined. The general moment identities follow from the
	membership representation; the numerical comparisons
	check its implementation and do not establish uniform
	accuracy over parameter values.
	
	General conservation identities and additional
	mixed-moment checks are discussed in
	\cref{sec:calculations}.
	
	\paragraph{Matched means and different fluctuations.}
	
	The results in \cref{tab:ts-moments} illustrate the
	distinction between marginal inclusion probabilities
	and multi-point dependence.
	
	Within each panel, the seven models have identical
	mean threshold occupancy measures.
	Their variances differ substantially.
	
	For heterogeneous allocations, the smallest variance
	occurs on $\Sphere^3$ and the largest in the
	causal-diamond model:
	\[
	0.00268409
	\quad\text{and}\quad
	0.08995913,
	\]
	respectively. The variance ratio is approximately
	$33.5$.
	
	For identical allocation sizes, the corresponding
	variances are
	\[
	0.00205001
	\quad\text{and}\quad
	0.09104345,
	\]
	giving a ratio of approximately $44.4$.
	
	A further distinction appears when the Euclidean
	and spherical models are compared by dimension.
	
	In both size configurations, the clipped Euclidean
	ball models exhibit the ordering
	\begin{equation}
		\Var_{B^1}(X_{\geq2})
		<
		\Var_{B^2}(X_{\geq2})
		<
		\Var_{B^3}(X_{\geq2}),
		\label{eq:ts-ball-order}
	\end{equation}
	whereas the spherical models exhibit the reverse
	dimensional ordering
	\begin{equation}
		\Var_{\Sphere^1}(X_{\geq2})
		>
		\Var_{\Sphere^2}(X_{\geq2})
		>
		\Var_{\Sphere^3}(X_{\geq2}).
		\label{eq:ts-sphere-order}
	\end{equation}
	
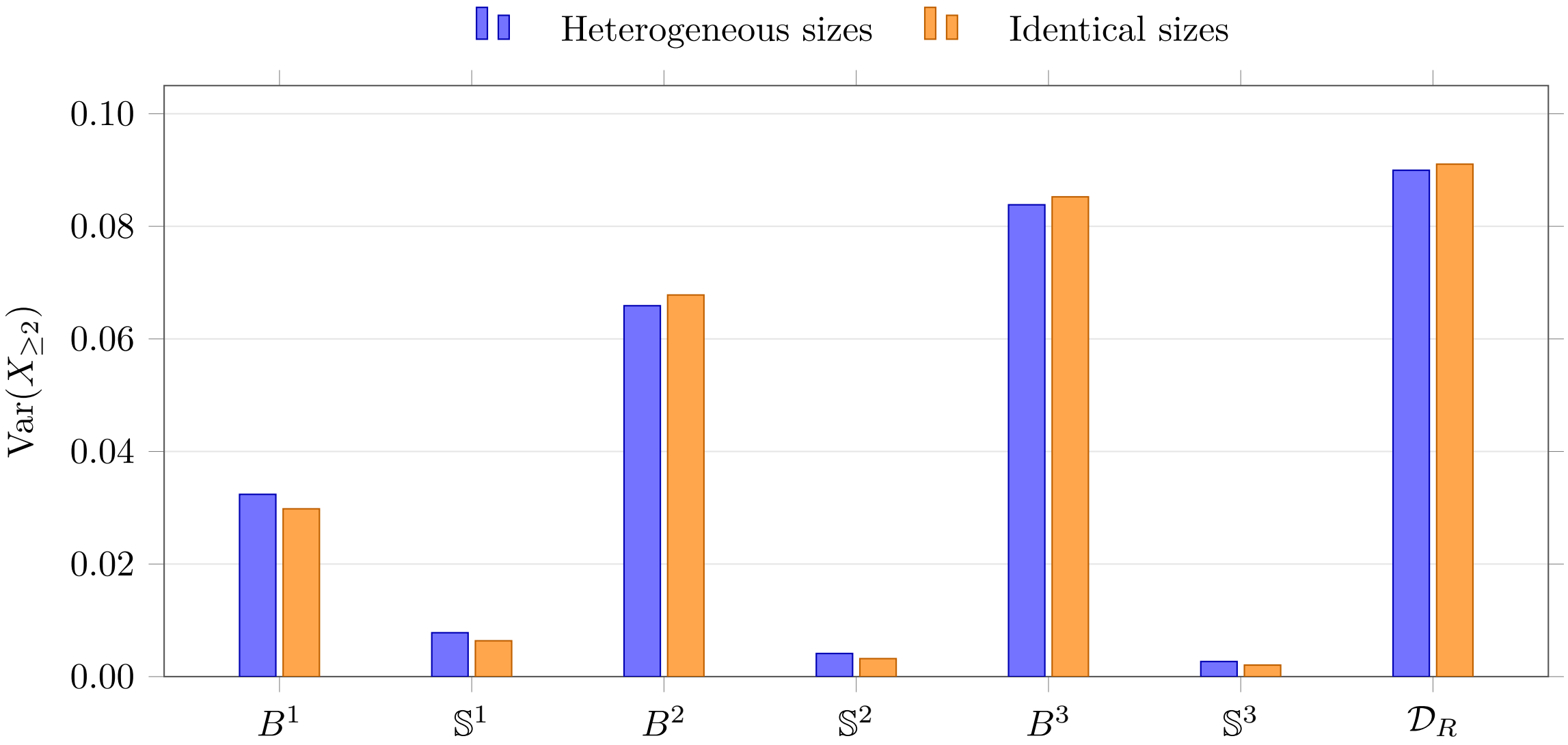
\begin{figure}[htbp]
		\centering
		
		\begin{tikzpicture}
			
			\begin{axis}[
				width=0.96\linewidth,
				height=7.3cm,
				ybar,
				bar width=10pt,
				ymin=0,
				ymax=0.105,
				ylabel={$\Var(X_{\geq2})$},
				symbolic x coords={B1,S1,B2,S2,B3,S3,D4},
				xtick=data,
				xticklabels={
					$B^1$,
					$\Sphere^1$,
					$B^2$,
					$\Sphere^2$,
					$B^3$,
					$\Sphere^3$,
					$\mathcal{D}_R$
				},
				ytick={0,0.02,0.04,0.06,0.08,0.10},
				scaled y ticks=false,
				yticklabel style={
					/pgf/number format/fixed,
					/pgf/number format/fixed zerofill,
					/pgf/number format/precision=2
				},
				enlarge x limits=0.10,
				ymajorgrids=true,
				grid style={gray!20},
				axis line style={black!65},
				tick align=outside,
				legend style={
					at={(0.5,1.04)},
					anchor=south,
					legend columns=2,
					draw=none,
					font=\small,
					column sep=12pt
				},
				tick label style={font=\small},
				label style={font=\small}
				]
				
				\addplot[
				draw=blue!70!black,
				fill=blue!55
				]
				coordinates {
					(B1,0.03238294)
					(S1,0.00779844)
					(B2,0.06589456)
					(S2,0.00410940)
					(B3,0.08382618)
					(S3,0.00268409)
					(D4,0.08995913)
				};
				
				\addplot[
				draw=orange!75!black,
				fill=orange!70
				]
				coordinates {
					(B1,0.02980865)
					(S1,0.00636694)
					(B2,0.06780159)
					(S2,0.00319934)
					(B3,0.08524145)
					(S3,0.00205001)
					(D4,0.09104345)
				};
				
				\legend{
					Heterogeneous sizes,
					Identical sizes
				}
				
			\end{axis}
			
		\end{tikzpicture}
		
		\caption{
			Variance of the double-coverage fraction across
			seven geometric models with $T=3$ and $t=2$.
			The individual one-point inclusion probabilities
			are matched across models within each size
			configuration, so the entire expected occupancy
			spectrum is unchanged within that configuration.
			The clipped Euclidean and spherical families
			exhibit opposite dimensional orderings for the
			parameters examined.
		}
		\label{fig:ts-variance}
		
	\end{figure}

	\Cref{fig:ts-variance} displays these two dimensional
	orderings alongside the causal-diamond results.
	The variances are obtained from the analytic first
	moments and the deterministic second-moment
	calculations.
	
	These orderings concern the allocation mechanisms
	and parameter values examined here.
	They are not asserted as universal dimension
	monotonicity results.
	
	In particular, the Euclidean models use clipped
	placements, whereas the spherical models use caps
	of deterministic measure.
	The comparison therefore reflects differences in
	both geometry and allocation mechanism and does
	not isolate an effect of curvature alone.
	
	The variance decomposition in
	\cref{eq:ts-decomposition} identifies one structural
	difference between the models.
	Fixed-radius spherical caps have deterministic
	measure, so their singleton contributions vanish.
	Clipping in the Euclidean and causal-diamond models
	introduces variation in the individual allocation
	measures. The remaining interaction terms depend on
	the spatial inclusion structure.
	
	The higher moments also display substantial differences.
	In both configurations, the estimated fourth moment of
	the causal-diamond model is approximately $14.6$ times
	that of $\Sphere^3$.
	
	Changing from heterogeneous to identical allocation
	sizes does not produce a common direction of variance
	change across the seven models.
	Although the average individual inclusion probability
	is $0.35$ in both configurations, their threshold means
	also differ slightly.
	
	The comparison therefore reflects the joint effects of
	allocation geometry, placement law and size configuration,
	rather than dimension or curvature alone.
	
	In summary, matching all one-point inclusion probabilities
	determines the mean threshold measure but does not determine
	its variance or higher moments.
	The seven models share the same threshold membership
	constraints, while their containment kernels and
	configuration laws determine the resulting fluctuations.
	
	
	\section{Representative exact calculations and internal checks}
	\label{sec:calculations}
	
	The preceding section examined a common threshold statistic
	across several geometric allocation models.
	We now return to the general occupancy representation.
	
	The following calculations illustrate three complementary
	aspects of the framework: recovery of finite probability
	distributions from factorial moments, exact evaluation of
	geometric occupancy moments, and independent checks
	involving different occupancy classes.
	
	The terminal-class calculations below provide exact
	special cases of threshold coverage, while the
	mixed-class calculations go beyond a single threshold
	statistic.
	
	\subsection{A finite distribution recovered from MAO moments}
	\label{subsec:exact-finite}
	
	Take $n=4$, $T=2$ and $m_1=m_2=2$.
	For $J=K_2$, the distinct-label factorial-moment formula
	gives
	\[
	\E J=1,
	\qquad
	\E\fall{J}{2}=\frac13,
	\qquad
	\E\fall{J}{\ell}=0
	\quad(\ell\geq3).
	\]
	
	The inversion formula yields
	\[
	\Prob(J=0)=\frac16,
	\qquad
	\Prob(J=1)=\frac23,
	\qquad
	\Prob(J=2)=\frac16.
	\]
	
	Since $K_0=J$ and $K_1=4-2J$, this also gives the
	complete joint spectrum law.
	It is the two-set, fixed-measure constraint that permits
	recovery from a single marginal in this example;
	the general calculation uses mixed spectrum moments.
	
	\begin{table}[htbp]
		\centering
		
		\renewcommand{\arraystretch}{1.15}
		
		\begin{tabular}{@{}cccc@{}}
			\toprule
			$K_2$ & $(K_0,K_1,K_2)$ & Probability & $X_2$\\
			\midrule
			0 & $(0,4,0)$ & $1/6$ & $0$\\
			1 & $(1,2,1)$ & $2/3$ & $1/4$\\
			2 & $(2,0,2)$ & $1/6$ & $1/2$\\
			\bottomrule
		\end{tabular}
		
		\caption{A complete finite occupancy distribution obtained
			from factorial moments and the two-set fixed-size
			constraints.}
		\label{tab:exact-finite-law}
		
	\end{table}
	
	For cyclic half-blocks on $\Z_4$, the corresponding
	probabilities of $K_2=0,1,2$ are $1/4,1/2,1/4$.
	The expected spectra agree, and the two values of
	$\Var(X_2)$ are $1/48$ and $1/32$, respectively,
	in agreement with the finite variance comparison
	of \cref{sec:fluctuations}.
	
	This example gives a finite analogue of the
	matched-marginal distinction observed in
	\cref{sec:threshold-spaces}: the expected occupancy
	spectrum alone does not determine the occupancy
	distribution.
	
	\subsection{Geometric calculations from the same coefficients}
	\label{subsec:exact-geometric}
	
	For $T=2$, the terminal occupancy class coincides
	with the double-coverage threshold:
	\[
	X_2=X_{\geq2}.
	\]
	Accordingly, the exact geometric calculations in
	\cref{tab:exact-geometric} are special cases of
	\cref{eq:ts-terminal}.
	
	Unlike the intermediate-threshold examples of
	\cref{sec:threshold-spaces}, the terminal-class
	calculation requires both test points to be contained
	in every allocation. This permits explicit evaluation
	of the remaining configuration integrals in several
	models.
	
	\begin{table}[htbp]
		\centering
		
		\small
		\renewcommand{\arraystretch}{1.30}
		\setlength{\tabcolsep}{5pt}
		
		\begin{tabular*}{\linewidth}
			{@{\extracolsep{\fill}}llll@{}}
			\toprule
			
			Two-set allocation
			& $\E X_2$
			& $\E[X_2^2]$
			& $\Var(X_2)$\\
			
			\midrule
			
			Unit circle, semicircles
			& $1/4$
			& $1/12$
			& $1/48$
			\\
			
			Unit circle, lengths $0.70,0.65$
			& $0.455$
			& $0.2185$
			& $0.011475$
			\\
			
			Unit interval, clipped lengths $1/2,1/2$
			& $1/9$
			& $7/216$
			& $13/648$
			\\
			
			Sphere, hemispheres
			& $1/4$
			& $\dfrac18-\dfrac{1}{2\pi^2}$
			& $\dfrac1{16}-\dfrac{1}{2\pi^2}$
			\\
			
			Unit cube in $\R^d$, clipped half-cubes
			& $9^{-d}$
			& $(7/216)^d$
			& $(7/216)^d-81^{-d}$
			\\
			
			\bottomrule
			
		\end{tabular*}
		
		\caption{Representative exact geometric results.
			Each second moment uses the terminal-class coefficient
			of the same two-point membership generating function.}
		\label{tab:exact-geometric}
		
	\end{table}
	
	For two arcs on the unit circle, let
	\[
	c=(a+b-1)_+,
	\qquad
	u=\min(a,b)-c,
	\qquad
	v=\max(a,b)-c.
	\]
	The exact overlap variance is
	\[
	u^2v(1-v)-\frac{u^3}{3},
	\]
	as derived in Appendix~A.
	
	The long-arc row of \cref{tab:exact-geometric}
	follows without numerical quadrature.
	The same appendix gives the full mixed spectrum
	moments for two arcs.
	
	For hemispheres, the lens kernel is linear in the
	angular separation, but the target density
	$\sin\theta/2$ differs from the uniform distance
	density on a circle.
	Consequently, the two models with one-point
	probabilities $1/2$ have different spectrum
	covariances.
	
	For clipped intervals and cubes, in contrast, random
	individual measures also enter through the singleton
	terms of the covariance decomposition.
	
	For two semicircles, the overlap fraction is uniform
	on $[0,1/2]$, so that
	\begin{equation}
		\E[X_2^\ell]=\frac{1}{2^\ell(\ell+1)},
		\qquad \ell\geq1.
		\label{eq:exact-semicircle-moments}
	\end{equation}
	
	In particular,
	\[
	\E[X_2]=\frac14,
	\qquad
	\E[X_2^2]=\frac1{12},
	\qquad
	\E[X_2^3]=\frac1{32},
	\qquad
	\E[X_2^4]=\frac1{80}.
	\]
	These values provide continuous higher-order
	benchmarks independent of a randomized membership
	calculation.
	
	\subsection{General evaluation and mixed-moment checks}
	\label{subsec:general-checks}
	
	The threshold-specific recursion and randomized
	verification in \cref{sec:threshold-spaces} concern
	a common class $\mathcal B_t$ at every test column.
	
	For arbitrary occupancy classes, including different
	exact-depth classes, the general coefficient recursion
	of Appendix~B applies without the threshold truncation.
	
	At order $\ell$, the calculation begins by specifying
	the occupancy classes and the relevant configuration
	measure. The row probabilities are obtained from the
	allocation law, either directly or through containment
	probabilities. Summation or integration then uses
	coincidence partitions, configuration orbits or a
	model-specific relative-coordinate reduction.
	
	The recurrence is exact for the supplied row weights.
	In geometric calculations, numerical kernel evaluation
	and outer integration can introduce separate errors.
	
	\paragraph{General consistency identities.}
	
	Several checks apply to all calculations.
	Each row satisfies
	\[
	g_{r,\bx}(1,\ldots,1)=1.
	\]
	Row probability arrays must be nonnegative and
	normalized, and the joint depth array must have the
	correct one-point marginals.
	
	The occupancy spectrum also satisfies
	\[
	\sum_{k=0}^{T}X_k=1,
	\qquad
	\sum_{k=0}^{T}kX_k
	=
	\sum_{r=1}^{T}\muN(A_r).
	\]
	
	In particular, independence implies
	\begin{equation}
		\Var\left(\sum_{k=0}^{T}kX_k\right)
		=
		\sum_{r=1}^{T}\Var(\muN(A_r)).
		\label{eq:general-weight-check}
	\end{equation}
	
	This is a check of the weighted-mass identity also in
	clipped models, not a claim that their weighted mass
	is deterministic.
	
	The threshold measures provide an equivalent identity,
	since
	\[
	\sum_{t=1}^{T}X_{\geq t}
	=
	\sum_{k=0}^{T}kX_k.
	\]
	Consequently,
	\begin{equation}
		\sum_{t=1}^{T}\sum_{s=1}^{T}
		\Cov(X_{\geq t},X_{\geq s})
		=
		\sum_{r=1}^{T}\Var(\muN(A_r)).
		\label{eq:threshold-weight-check}
	\end{equation}
	
	For two fixed-measure allocations, the additional
	spectrum covariance constraints of
	\cref{sec:fluctuations} provide further checks.
	Finite calculations can also be compared with direct
	allocation enumeration, as in
	\cref{tab:exact-finite-law}.
	
	\paragraph{Exact finite threshold checks.}
	
	A separate finite-population calculation takes
	$n=5$, $T=3$ and $t=2$.
	Let $P_k$ denote the probability that $k$ specified
	distinct labels all attain the threshold.
	
	The coincidence-partition formula gives
	\begin{equation}
		\E[X_{\geq t}^{\,\ell}]
		=
		\frac{1}{n^\ell}
		\sum_{k=1}^{\min(\ell,n)}
		\Stirling{\ell}{k}
		\fall{n}{k}P_k.
		\label{eq:finite-threshold-check}
	\end{equation}
	
	For a row corresponding to a uniform allocation of
	size $m_r$, the probability of exactly the specified
	membership pattern $S\subseteq[k]$ is
	\[
	h_r(S)=
	\frac{\binom{n-k}{m_r-|S|}}{\binom{n}{m_r}},
	\]
	where inadmissible binomial coefficients are
	interpreted as zero.
	
	The resulting ordinary moments can be checked by
	exhaustive enumeration of the complete allocation
	space. Both calculations use exact rational arithmetic.
	
	\begin{table}[htbp]
		\centering
		
		\renewcommand{\arraystretch}{1.30}
		
		\begin{tabular}{@{}lrrrrr@{}}
			\toprule
			
			Allocation sizes
			& Configurations
			& $M_1$
			& $M_2$
			& $M_3$
			& $M_4$
			\\
			
			\midrule
			
			$(2,3,2)$
			& 1000
			& $\frac{56}{125}$
			& $\frac{133}{625}$
			& $\frac{332}{3125}$
			& $\frac{173}{3125}$
			\\
			
			$(2,2,2)$
			& 1000
			& $\frac{44}{125}$
			& $\frac{17}{125}$
			& $\frac{176}{3125}$
			& $\frac{77}{3125}$
			\\
			
			\bottomrule
			
		\end{tabular}
		
		\caption{Exact finite threshold moments for $n=5$,
			$T=3$ and $t=2$.
			Each displayed value is obtained identically by
			exhaustive enumeration and the distinct-label formula.}
		\label{tab:finite-threshold-exact}
		
	\end{table}
	
	\paragraph{An independent finite-distribution check.}
	
	The two finite threshold examples also admit a direct
	distributional calculation independent of the
	membership recursion.
	
	Let $m_1=m_3=2$ and put
	\[
	J=|A_1\cap A_3|.
	\]
	Then
	\[
	\Prob(J=0,1,2)
	=
	\left(\frac3{10},\frac6{10},\frac1{10}\right),
	\]
	where the displayed vector lists the three
	probabilities in increasing order of $J$.
	
	Conditional on $J=j$, exactly $j$ labels have already
	attained the double-coverage threshold, while $4-2j$
	labels belong to exactly one of $A_1$ and $A_3$.
	Consequently,
	\[
	K_{\geq2}\mid J=j
	\ \overset{d}{=}\
	j+\operatorname{Hypergeometric}(5,4-2j,m_2).
	\]
	
	For allocation sizes $(2,3,2)$, the probabilities
	of $K_{\geq2}=1,2,3$ are
	\[
	\left(\frac3{50},\frac{16}{25},\frac3{10}\right),
	\]
	whereas for $(2,2,2)$ they are
	\[
	\left(\frac3{10},\frac{16}{25},\frac3{50}\right).
	\]
	
	It follows that, for every positive integer $\ell$,
	\begin{align*}
		M_\ell^{(2,3,2)}
		&=
		\frac{3+32\cdot2^\ell+15\cdot3^\ell}
		{50\cdot5^\ell},\\
		M_\ell^{(2,2,2)}
		&=
		\frac{15+32\cdot2^\ell+3\cdot3^\ell}
		{50\cdot5^\ell}.
	\end{align*}
	
	These expressions independently reproduce all eight
	entries in \cref{tab:finite-threshold-exact}.
	
	The reversal of the two distributions follows from
	a complement identity. Write $X_{\geq2}(A,B,C)$
	for the normalized double-coverage measure of
	three sets. Then
	\begin{equation}
		\boxed{
			X_{\geq2}(A,B,C)+X_{\geq2}(A,B^c,C)
			=
			\muN(A)+\muN(C).
		}
		\label{eq:three-complement-check}
	\end{equation}
	Indeed,
	\[
	\{D\geq2\}
	=
	(A\cap C)\mathbin{\dot\cup}
	\bigl(B\cap(A\triangle C)\bigr).
	\]
	Replacing $B$ by its complement and adding the
	two measures proves the identity.
	
	For the present finite examples,
	\[
	X_{\geq2}^{(2,3,2)}
	\ \overset{d}{=}\
	\frac45-X_{\geq2}^{(2,2,2)},
	\]
	so that their variances are identical:
	\[
	\Var(X_{\geq2}^{(2,3,2)})
	=
	\Var(X_{\geq2}^{(2,2,2)})
	=
	\frac{189}{15625}.
	\]
	
	All eight ordinary moments agree exactly.
	These checks concern an intermediate threshold and
	complement the terminal-class distribution recovery
	in \cref{subsec:exact-finite}.
	
	\paragraph{A nonterminal mixed covariance.}
	
	A check involving two different exact-depth classes
	uses three independently translated balls of radii
	$(0.35,0.50,0.65)$ clipped to the unit $d$-ball,
	with centres uniform in balls of radii $1+a_r$.
	
	The mixed moment uses the coefficient $[uv^2]$ in
	the common two-point generating function, and the
	covariance subtracts the product of the two one-point
	class probabilities.
	
	In particular,
	\begin{equation}
		\begin{aligned}
			\E[X_1X_2]
			&=
			\int_0^2
			[uv^2]\prod_{r=1}^{3}P_r(u,v;\rho)
			\,w_{d,1}(\rho)\,\dd\rho,\\
			\Cov(X_1,X_2)
			&=
			\E[X_1X_2]-\E[X_1]\E[X_2].
		\end{aligned}
		\label{eq:mixed-ball-check}
	\end{equation}
	
	The deterministic results from
	\texttt{crosscheck\_ball\_covariance.py}
	are reported in \cref{tab:mixed-ball-check}.
	
	\begin{table}[htbp]
		\centering
		
		\renewcommand{\arraystretch}{1.15}
		
		\begin{tabular}{@{}crr@{}}
			
			\toprule
			
			$d$
			& $\E[X_1X_2]$
			& $\Cov(X_1,X_2)$
			\\
			
			\midrule
			
			1
			& $0.08477789936401048$
			& $-0.01296974795340862$
			\\
			
			2
			& $0.008551016936640716$
			& $0.0001056084970574682$
			\\
			
			3
			& $0.0005967993712016314$
			& $0.0001811832812404514$
			\\
			
			\bottomrule
			
		\end{tabular}
		
		\caption{Deterministic mixed-moment and covariance
			checks for three independently allocated balls clipped
			to the unit $d$-ball.}
		\label{tab:mixed-ball-check}
		
	\end{table}
	
	The script checks coefficient convolution with the
	beta-function kernels against explicit hit-pattern
	enumeration with elementary kernels.
	Both integrations split at $\rho=2a_r$; the first
	uses Gauss--Legendre quadrature and the second
	adaptive quadrature.
	
	In dimensions one and three, the piecewise-polynomial
	integrands also permit exact rational integration.
	This checks a nonterminal joint-depth coefficient as
	well as the kernel and configuration measure.
	It does not require a Monte Carlo estimate to resolve
	the small positive covariance in dimension two.
	
	The fixed-radius mixed-class comparison here and the
	matched-marginal threshold comparison in
	\cref{sec:threshold-spaces} address different questions.
	The former checks individual mixed coefficients for
	specified allocation radii; the latter compares a
	common aggregate statistic under controlled one-point
	inclusion probabilities.
	
	Together, these calculations illustrate the use of
	the same membership representation for finite
	distribution recovery, exact geometric moments,
	threshold coverage and mixed occupancy fluctuations.
	
	
	\section{Discussion and conclusion}
	\label{sec:conclusion}
	
	Multi-set allocation occupancy concerns the joint occupancy
	spectrum. Its mixed moments, including moments of exact-depth,
	threshold and overlapping classes, follow from the same
	row--column calculation. The test-point identity is classical;
	the role of the MAO representation is to make its integrand
	explicit. For a given collection of occupancy classes, the
	column constraints remain the same across allocation models,
	while the independent allocation laws supply the row
	probabilities.
	
	Two reductions explain how this representation connects
	finite sampling with geometric coverage. Coincidence
	partitions identify the test columns that refer to the same
	point and account for the mass of each coincidence layer.
	Within a layer, orbit reduction groups distinct-point
	configurations with the same weights when the allocation
	laws admit suitable symmetries. For independent uniform
	subsets of prescribed sizes, the symmetric group makes each
	feasible distinct-label layer a single orbit, and the row
	weights recover the finite falling-factorial moment formula
	without a limiting argument. In geometric models, relative
	configuration variables generally remain to be integrated.
	Such a reduction can also be useful in a clipped window,
	even when translations do not preserve the observation
	space.
	
	The distinction between one-point and pairwise inclusion
	already matters at second order. The orthogonal covariance
	decomposition separates occupancy-class coefficients from
	allocation-dependent integrals for the entire spectrum
	covariance matrix. In the two-set fixed-size comparison,
	uniform subsets and cyclic blocks have identical one-point
	inclusion probabilities and coincide on the diagonal
	contribution, yet their variances differ because of their
	distinct-pair inclusion weights. The cyclic discretization
	preserves relative-position effects and approximates the
	semicircle spectrum at every fixed moment order.
	
	\paragraph{Threshold coverage and geometric fluctuations.}
	
	Threshold coverage illustrates both the computational use
	of the framework and the importance of spatial dependence.
	Once a test column reaches depth $t$, its precise subsequent
	depth no longer matters, which permits a truncated depth
	recursion. The second moment reduces to a one-dimensional
	integral in the Euclidean ball and spherical models of
	dimensions one to three, and to a two-dimensional integral
	in the aligned causal-diamond model in four-dimensional
	Minkowski spacetime.
	
	In the seven-model comparison of \cref{sec:threshold-spaces},
	the individual one-point inclusion probabilities are matched
	across models within each size configuration. This fixes the
	entire expected occupancy spectrum, not just the mean
	double-coverage fraction. Nevertheless, the ratio of the
	largest to the smallest double-coverage variance is
	approximately $33.5$ for heterogeneous sizes and $44.4$
	for identical sizes. In both configurations, variance
	increases with dimension across the three clipped Euclidean
	ball models and decreases across the three spherical-cap
	models. These orderings concern the placement laws and
	parameters examined; they do not establish dimension
	monotonicity in general or isolate an effect of curvature.
	
	The covariance decomposition identifies one structural
	difference between these models. Spherical caps of prescribed
	angular radius have deterministic measure, so the
	single-allocation variance contributions vanish. Clipping
	generally makes individual allocation measures random and
	allows those contributions to be nonzero. Interactions among
	two or more allocations also depend on the spatial inclusion
	kernels and the test-configuration measure. Quantifying the
	separate contributions would help determine how much of the
	observed variance gap is associated with clipping and how
	much is associated with interactions.
	
	\paragraph{Scope and future directions.}
	
	The representation is exact at arbitrary moment order, but
	this does not guarantee computational tractability at high
	orders. In geometric models, configuration reduction must be
	weighed against the cost of evaluating higher-point
	containment probabilities and integrating over the remaining
	variables. In the seven-model experiments, the means are
	analytic, the second moments are evaluated by deterministic
	quadrature, and randomized membership estimates through
	fourth order are checked against direct deployment
	simulations. The exact two-arc moments provide additional
	references through fourth order for those benchmark cases.
	These checks assess the numerical evaluation for the models
	and parameters examined, rather than the validity of the
	general moment identity.
	
	The observed dimension trends motivate comparisons under
	more closely controlled placement mechanisms and the study
	of dimension-dependent variance bounds. Normal and Poisson
	approximations require further assumptions on the allocation
	sequence; relevant tools include
	\citet{BarbourHolstJanson1992,ChenShao2004,Chatterjee2008}.
	The present framework concerns occupancy measures rather
	than topological or curvature-valued statistics, which
	require additional geometric information.
	
	In summary, finite sampling and geometric coverage share
	the same membership constraints, while the row probabilities
	and the distribution of test-point configurations determine
	how the moments are evaluated. Matching the expected
	occupancy spectrum does not determine its fluctuations.
	The common representation makes it possible to calculate
	and compare those fluctuations without developing a
	separate moment formalism for each allocation model.
	
	\textbf{Funding:}~This research was supported by the National Natural
	Science Foundation of China (82473137, 82273978)
	
	\textbf{Conflict of interest:}~The authors declare no competing
	interests.
	
	\textbf{Data availability:}~No empirical dataset was generated or
	analyzed for the theoretical results presented in this article.
	
	\textbf{Code availability:}~The python code used to validate the
	formulas is provide in the supplementary material.
	
	\textbf{Author contributions:}~XGM developed the hypothesis, performed
	mathematical induction, wrote the manuscript. XYX discussed the details,
	wrote and revised the manuscript.
	
	\textbf{Acknowledgements}
	
	An OpenAI language model (ChatGPT) was used for language editing and
	limited assistance with the presentation of numerical results. The
	author developed the mathematical theory and the core computational
	implementation, independently verified the results, and takes full
	responsibility for the content of the manuscript.
	
	\appendix
	\section{Circular vacancy and overlap formulas}
	\label{app:circle}
	
	\subsection{Heterogeneous vacancy moments}
	
	Consider independent uniform arcs of lengths
	$a_1,\ldots,a_T$ on the unit circle.
	The cyclic spacings of $\ell$ independent uniform
	test points, starting from one designated test point,
	have distribution
	$$
	(G_1,\ldots,G_\ell)
	\sim\operatorname{Dirichlet}(1,\ldots,1).
	$$
	See \citet{Pyke1965,Holst1980} for spacing methods.
	Given these spacings, an arc of length $a_r$ avoids
	all the test points with probability
	$\sum_{i=1}^{\ell}(G_i-a_r)_+$. Hence
	\begin{equation}
		\boxed{
			\E[X_0^\ell]
			=
			(\ell-1)!
			\int_{\Delta_{\ell-1}}
			\prod_{r=1}^{T}
			\left\{\sum_{i=1}^{\ell}(g_i-a_r)_+\right\}
			\,\dd g_1\cdots\dd g_{\ell-1},
		}
		\label{eq:vacancy}
	\end{equation}
	where
	$\Delta_{\ell-1}=\{g_i\ge0:\sum_i g_i=1\}$,
	with $g_\ell=1-\sum_{i<\ell}g_i$. For $\ell=1$,
	the integral means evaluation at $g_1=1$.
	This is the empty-row case of the MAO representation
	and preserves each individual arc length.
	
	For an explicit finite evaluation, expand the product
	over maps $f:[T]\to[\ell]$. Put
	$R_i=f^{-1}(i)$ and $m_i=|R_i|$. For a nonempty fiber
	let $b_i=\max_{r\in R_i}a_r$, and use $b_i=0$ otherwise.
	Define the coefficients by
	$$
	\prod_{r\in R_i}(s+b_i-a_r)
	=
	\sum_{k=0}^{m_i}c_{i,k}s^k.
	$$
	The empty-fiber polynomial is one. The result is
	\begin{equation}
		\begin{aligned}
			\E[X_0^\ell]
			={}&(\ell-1)!
			\sum_{f:[T]\to[\ell]}
			\sum_{0\le k_i\le m_i}
			\frac{\prod_i c_{i,k_i}k_i!}
			{(\ell-1+\sum_i k_i)!}
			\\
			&\hspace{8mm}\times
			\left(1-\sum_i b_i\right)_+^{\ell-1+\sum_i k_i}.
		\end{aligned}
		\label{eq:heterogeneousvacancy}
	\end{equation}
	Indeed, each term vanishes outside $g_i\ge b_i$ for
	all $i$. Shift $g_i=b_i+s_i$ and integrate the resulting
	monomials over the residual simplex. Boundary parameter
	cases can be taken by continuity.
	
	\subsection{Equal arc lengths}
	
	If all $a_r=a$, a map with $j$ occupied fibers
	contributes a shifted-simplex factor
	$(1-ja)_+^{T+\ell-1}$. For fixed occupied fibers
	and positive sizes $m_i$ summing to $T$, the number
	of maps is $T!/\prod_i m_i!$, which cancels the
	fiber factorials from the integral. Counting the
	choices of occupied fibers and positive sizes gives
	\begin{equation}
		\boxed{
			\E[X_0^\ell]
			=
			\binom{T+\ell-1}{T}^{-1}
			\sum_{j=1}^{\min(T,\ell)}
			\binom{\ell}{j}\binom{T-1}{j-1}
			(1-ja)_+^{T+\ell-1}.
		}
		\label{eq:equalvacancy}
	\end{equation}
	This recovers the classical circular vacancy moment
	expression \citep{SiegelSpace,Siegel1978,Henze1986}.
	For example,
	$$
	\E X_0=(1-a)^T,\qquad
	\E[X_0^2]=
	\frac{
		2(1-a)^{T+1}+(T-1)(1-2a)_+^{T+1}
	}{T+1}.
	$$
	Since $X_{\ge1}=1-X_0$, coverage moments follow by
	binomial expansion.
	
	\subsection{Two arcs of arbitrary lengths}
	
	Let $Y$ be the overlap fraction of arcs with
	$0<a\le b$ and $a+b\le1$. Its law has an atom
	$1-a-b$ at zero, an atom $b-a$ at $a$, and
	density $2$ on $(0,a)$. Hence, for $\ell\ge1$,
	\begin{equation}
		\E[Y^\ell]
		=
		a^\ell\left(b-\frac{\ell-1}{\ell+1}a\right).
		\label{eq:arcmoments}
	\end{equation}
	The same moment formula holds for $a=0$, when
	$Y=0$ almost surely.
	
	For arbitrary $a,b$, define $c,u,v$ as in
	\cref{sec:calculations}. If $a+b>1$, the overlap
	of the two complementary arcs has lengths $u,v$ and
	equals $Y-c$ in measure. If $a+b\le1$, then $c=0$
	and no complementation is needed. Thus
	$Y\overset{\mathrm d}=c+Z$, where $Z$ is the overlap
	of arcs of lengths $u\le v$ with $u+v\le1$.
	It follows that
	\begin{equation}
		\E[Y^\ell]=
		c^\ell+
		\sum_{k=1}^{\ell}\binom{\ell}{k}c^{\ell-k}
		u^k\left(v-\frac{k-1}{k+1}u\right).
		\label{eq:allarc}
	\end{equation}
	In particular, $\Var(Y)=u^2v(1-v)-u^3/3$.
	
	The two-arc spectrum is
	$$
	X_0=1-a-b+Y,\qquad X_1=a+b-2Y,\qquad X_2=Y.
	$$
	Substituting these affine expressions into any product
	of spectrum components or class sums reduces its
	expectation to \eqref{eq:allarc}. For semicircles,
	$$
	Y\sim\operatorname{Unif}[0,1/2],
	\qquad \E[Y^\ell]=\frac{1}{2^\ell(\ell+1)}.
	$$
	
	\section{Coefficient recursions}
	\label{app:recursion}
	
	For fixed test points, let
	$$
	c_r(\mathbf t;\bx)
	=
	[u_1^{t_1}\cdots u_\ell^{t_\ell}]
	\prod_{s=1}^{r}g_{s,\bx}(\bu).
	$$
	If $\mathbf e_S$ is the indicator vector of
	$S\subseteq[\ell]$, then
	\begin{equation}
		c_r(\mathbf t;\bx)=
		\sum_{S\subseteq[\ell]}
		h_r(S;\bx)c_{r-1}(\mathbf t-\mathbf e_S;\bx).
		\label{eq:recursion}
	\end{equation}
	Initialize $c_0(\mathbf0;\bx)=1$ and all other
	coefficients at zero. Indices outside the current
	support contribute zero. Finally,
	$$
	\WW_{\bB}(\bx)=
	\sum_{\substack{t_j\in B_j\\j\in[\ell]}}
	c_T(\mathbf t;\bx).
	$$
	
	The direct row--column sum has at most $2^{T\ell}$
	matrix terms at a configuration. In the dense
	recursion, the stage-$r$ array has at most
	$(r+1)^\ell$ entries. Using two successive arrays
	requires $O((T+1)^\ell)$ storage for the coefficients
	and at most $O(T2^\ell(T+1)^\ell)$ scalar arithmetic
	operations, excluding the cost of obtaining the row
	weights and integrating over configurations. Thus,
	for fixed order, the coefficient calculation is
	polynomial in $T$ in this arithmetic count. It
	can still grow rapidly with $\ell$. Coincidence
	partitions can reduce the number of columns on a
	layer, but enumerating all partitions is not
	necessarily efficient at high order. In the finite
	uniform case, equivalent partition terms can reuse
	the same coefficient array for their number of
	blocks; in translation models one can also use
	\eqref{eq:torusall} directly.
	
	At two points in a balanced model, write
	$a_r=1-2p_r+q_r$ and $b_r=p_r-q_r$ at the
	given configuration. The joint depth probabilities
	satisfy
	\begin{align}
		P_r(i,j)
		={}&a_r P_{r-1}(i,j)
		+b_r P_{r-1}(i-1,j)\notag\\
		&+b_r P_{r-1}(i,j-1)
		+q_r P_{r-1}(i-1,j-1).
		\label{eq:tworecursion}
	\end{align}
	Here $P_0(0,0)=1$ and the other initial entries
	are zero. This evaluates all exact-depth
	second-moment integrands at once; thresholds or
	overlapping classes require only coefficient sums.
	
	For the covariance coefficients, put
	$N_{-S}=\sum_{r\notin S}\xi_r$ and $s=|S|$.
	Multi-affinity gives
	$$
	\partial_SF_B(\bp)=
	\E\left[
	\sum_{j=0}^{s}(-1)^{s-j}\binom sj
	\ind_{\{N_{-S}+j\in B\}}
	\right].
	$$
	A Poisson-binomial recursion for $N_{-S}$ therefore
	evaluates the class coefficients in
	\eqref{eq:covariance}, separately from the
	allocation integrals.
	
	\section{Intersection volume of aligned causal diamonds}
	\label{app:diamond-overlap}
	
	We derive \cref{eq:ts-diamond-overlap} for two causal
	diamonds with common temporal half-height $a$ and
	common time-axis orientation.
	
	Let $\rho$ and $\delta$ denote their spatial and
	absolute temporal separations, respectively.
	If $\rho+\delta\geq2a$, their intersection has zero
	four-volume.
	
	Suppose henceforth that
	\[
	h=2a-\rho-\delta>0.
	\]
	
	\subsection{Timelike or null separation}
	
	Suppose $\rho\leq\delta$.
	The later past tip and the earlier future tip
	determine the intersection as an Alexandrov interval.
	
	The proper duration between these endpoints is
	\[
	\tau=\sqrt{(2a-\delta)^2-\rho^2}.
	\]
	
	An Alexandrov interval of proper duration $\tau$
	has four-volume
	\[
	V(\tau/2)=\frac{\pi}{24}\tau^4.
	\]
	
	Consequently,
	\begin{equation}
		L_a(\rho,\delta)
		=
		\frac{\pi}{24}
		\left[(2a-\delta)^2-\rho^2\right]^2.
		\label{eq:app-diamond-time}
	\end{equation}
	
	\subsection{Spacelike separation}
	
	Suppose $\rho>\delta$ and place the temporal midpoint
	of the two centres at zero.
	
	At time $s$, the spatial sections are two
	three-dimensional balls with radii
	\[
	u=a-|s+\delta/2|,
	\qquad
	v=a-|s-\delta/2|.
	\]
	
	For positive radii satisfying
	$|u-v|<\rho<u+v$, the volume of their intersection is
	\begin{equation}
		\Lambda(u,v;\rho)
		=
		\frac{\pi(u+v-\rho)^2}{12\rho}
		\left[
		\rho^2+2\rho(u+v)-3(u-v)^2
		\right].
		\label{eq:app-diamond-ball}
	\end{equation}
	
	The time-slice integral is symmetric about $s=0$.
	
	For $0\leq s\leq\delta/2$,
	\[
	u+v=2a-\delta,
	\qquad
	|u-v|=2s.
	\]
	
	For $\delta/2<s<a-\rho/2$,
	\[
	u+v=2a-2s,
	\qquad
	|u-v|=\delta.
	\]
	
	Since $\rho>\delta$, the partial-intersection
	formula applies throughout the interior of the
	nonempty time slices.
	
	The central contribution is
	\begin{align*}
		L_{\mathrm c}
		&=
		\frac{\pi h^2}{6\rho}
		\int_0^{\delta/2}
		\left[
		\rho^2+2\rho(2a-\delta)-12s^2
		\right]\dd s\\
		&=
		\frac{\pi h^2\delta}{12\rho}
		\left[
		\rho^2+2\rho(2a-\delta)-\delta^2
		\right].
	\end{align*}
	
	For the outer contribution, the substitution
	$y=2a-2s-\rho$ gives
	\begin{align*}
		L_{\mathrm o}
		&=
		\frac{\pi}{12\rho}
		\int_0^h
		y^2\left[3(\rho^2-\delta^2)+2\rho y\right]
		\dd y\\
		&=
		\frac{\pi}{12\rho}
		\left[
		(\rho^2-\delta^2)h^3+\frac{\rho h^4}{2}
		\right].
	\end{align*}
	
	Adding the two contributions yields
	\begin{equation}
		\begin{aligned}
			L_a(\rho,\delta)
			=
			\frac{\pi h^2}{12\rho}
			\biggl[
			&\delta\{
			\rho^2+2\rho(2a-\delta)-\delta^2
			\}\\
			&+(\rho^2-\delta^2)h
			+\frac{\rho h^2}{2}
			\biggr].
		\end{aligned}
		\label{eq:app-diamond-space}
	\end{equation}
	
	Combining the disjoint, timelike and spacelike cases
	gives \cref{eq:ts-diamond-overlap}.
	
	\subsection{Boundary identities and numerical checks}
	
	The two nonzero branches agree at $\rho=\delta$.
	The following identities provide additional checks:
	\begin{align*}
		L_a(0,0)
		&=\frac{2\pi}{3}a^4,\\
		L_a(0,\delta)
		&=\frac{\pi}{24}(2a-\delta)_+^4,\\
		L_a(\rho,0)
		&=\frac{\pi}{24}(2a-\rho)_+^3(2a+\rho),\\
		L_{\lambda a}(\lambda\rho,\lambda\delta)
		&=\lambda^4L_a(\rho,\delta),
		\qquad \lambda>0.
	\end{align*}
	
	For independent numerical evaluation, define the
	complete unequal-radius three-ball intersection
	function by
	\[
	\Lambda_*(u,v;\rho)
	=
	\begin{cases}
		0,
		&\min(u,v)\leq0,\\
		0,
		&\rho\geq u+v,\\
		\displaystyle
		\frac{4\pi}{3}\min(u,v)^3,
		&\rho\leq|u-v|,\quad u,v>0,\\
		\Lambda(u,v;\rho),
		&\text{otherwise}.
	\end{cases}
	\]
	The cases are evaluated in the displayed order.
	
	The four-dimensional intersection volume can then
	be evaluated independently as
	\begin{equation}
		\begin{aligned}
			L_a(\rho,\delta)
			=
			\int_{\R}
			\Lambda_*\bigl(
			&a-|s+\delta/2|,\\
			&a-|s-\delta/2|;\rho
			\bigr)\,\dd s.
		\end{aligned}
		\label{eq:app-diamond-slice}
	\end{equation}
	
	Comparison of the analytic expression with
	time-slice integration over 108 configurations
	gave a maximum normalized difference of
	$2.635\times10^{-16}$, as reported in
	\cref{tab:ts-validation}.
	
	The pair-configuration density follows from the
	displacement formula
	\[
	f_{\Delta}(z)
	=
	\frac{\operatorname{Vol}_4
		(\mathcal D_R\cap(\mathcal D_R+z))}
	{V(R)^2}.
	\]
	Integration over the spatial directions and both
	signs of the temporal displacement gives
	\[
	w_R^{\mathcal D}(\rho,\delta)
	=
	\frac{8\pi\rho^2L_R(\rho,\delta)}{V(R)^2},
	\]
	as used in \cref{eq:ts-diamond-second}.
	

	\end{document}